\documentclass[11pt,reqno]{amsart}
\usepackage[T1]{fontenc}
\usepackage{lmodern,amsmath,amssymb,mathtools,mathrsfs,microtype}
\usepackage[a4paper,margin=27mm]{geometry}
\usepackage[hidelinks]{hyperref}
\hypersetup{pdftitle={On Castelnuovo--Mumford regularity of symbolic powers},pdfauthor={Le Truong Hoang and Nguyen Thi Thanh Tam}}
\newtheorem{theorem}{Theorem}[section]
\newtheorem{lemma}[theorem]{Lemma}
\newtheorem{proposition}[theorem]{Proposition}
\newtheorem{corollary}[theorem]{Corollary}

\newcommand{\End}{\operatorname{end}}

\theoremstyle{definition}\newtheorem{question}[theorem]{Question}
\theoremstyle{remark}
\DeclareMathOperator{\Ass}{Ass}
\newcommand{\reg}{\operatorname{reg}}
\newcommand{\PP}{\mathbb P}\newcommand{\OO}{\mathcal O}
\newcommand{\m}{\mathfrak m}
\newcommand{\inw}{\operatorname{in}}\newcommand{\Sym}{\operatorname{Sym}}

\newcommand{\coker}{\operatorname{coker}}

\newcommand{\rk}{\operatorname{rk}}
\newcommand{\ord}{\operatorname{ord}}

\title[On Castelnuovo--Mumford regularity of symbolic powers]{On Castelnuovo--Mumford regularity\\ of symbolic powers}
\author{Le Truong Hoang}
\address[Le Truong Hoang]{Institute for Artificial Intelligence, VNU University of Engineering and Technology, Hanoi, Vietnam}
\email{hltruong@vnu.edu.vn} 
\email{truonghoangle@gmail.com}
\author{Nguyen Thi Thanh Tam}
\address [Nguyen Thi Thanh Tam]{Hung Vuong University, Phu Tho, Vietnam}
\email{nguyenthithanhtam@hvu.edu.vn}
\email{thanhtamnguyenhv@gmail.com}
\thanks{ChatGPT (OpenAI) was used in an iterative drafting process based on the authors\textquoteright{} research notes and detailed instructions, and to assist with subsequent revisions of the manuscript. The authors take responsibility for the final manuscript.}
\date{}
\begin{document}

\begin{abstract}
For a homogeneous ideal $I$ in a standard graded algebra over an algebraically closed field, let $r_n$ and $d_n$ denote the Castelnuovo--Mumford regularity of $I^{(n)}$ and the largest degree of a minimal generator of $I^{(n)}$, respectively.
In every characteristic, we construct a height-one prime in a normal standard graded domain for which the sets of limit points of $\log r_n/\log n$ and $\log d_n/\log n$ are both $[2,3]$.
For every $2<\beta<3$ and every $\lambda>0$, we have $r_n\sim d_n\sim\lambda n^\beta$ along a common subsequence.
The construction uses the nef cone of a product of elliptic curves.

In positive characteristic $p\ne3$, we show that $r_n/n$ has finite lower limit and infinite upper limit for the ideal of H\`a, Nguyen and Nguyen in a polynomial ring in five variables.
This proves their nonconvergence conjecture in characteristic two.
We obtain the same oscillation for a height-one prime in a quartic hypersurface ring.
For both ideals, $r_n=O(n)$ along $n=p^e$ and $d_n\ge c n\log n$ for some $c>0$ along a second common subsequence.
\end{abstract}
\maketitle
\section{Introduction}
For an integral subvariety $Z\subset\PP^N$ with ideal $P$, the symbolic power $P^{(n)}$ records vanishing to order $n$ or higher at the generic point of $Z$. How do the degrees of its equations and syzygies grow with $n$? We study the largest degree $\omega(P^{(n)})$ of a minimal generator and the Castelnuovo--Mumford regularity $\reg(P^{(n)})$.

Ordinary powers of a homogeneous ideal have eventually linear regularity \cite{CHT,Kod}. For an ideal sheaf $\mathcal I$ on $\PP^N$, Cutkosky, Ein and Lazarsfeld showed that $\reg(\mathcal I^n)/n$ tends to the nef threshold $s(\mathcal I)=\inf\{t:t\mu^*H-E\text{ is nef}\}$, where $\mu$ is the blowup along $\mathcal I$, $E$ its exceptional divisor and $H$ the hyperplane class \cite[Theorem~3.2]{CEL}. This threshold can be irrational even for a smooth space curve \cite{Paol,Cut}.

Niu proved $\reg(\mathcal I^{(n)})\le ns(\mathcal I)+O(1)$ when ordinary and symbolic powers agree away from finitely many points. He conjectured the bound for reduced complex projective schemes \cite[Theorem~2.8 and Conjecture~2.13]{Niu}. H\`a and Trung found an integral surface in $\PP^4$ over any field for which both $\reg(P^{(n)})$ and $\omega(P^{(n)})$ equal $\tfrac43 n^2+O(n)$, where $P$ is its defining prime \cite[Theorem~1.4]{HT}. This disproves Niu's conjecture over $\mathbb C$ and answers a question of Huneke \cite[Problem~0.5]{Hun06}.

Can the growth exponent vary along subsequences for a fixed subvariety? For a prime Weil divisor $B$ on a normal projective variety $Y$, the ideal sheaf of its $n$th symbolic thickening is $\mathcal O_Y(-nB)$. We take regularity with respect to a very ample divisor $H$.

\begin{theorem}\label{main-spectrum}
Over every algebraically closed field there exist a normal projective fourfold $Y$, a very ample divisor $H$, and a prime Weil divisor $B$ with the following properties. Write $R$ for the homogeneous coordinate ring, $\mathfrak p$ for the ideal of $B$, and set $r_n=\reg_H\mathcal O_Y(-nB)$ and $d_n=\omega(\mathfrak p^{(n)})$. The sets of accumulation points of $\log r_n/\log n$ and $\log d_n/\log n$ are both $[2,3]$. Moreover, for every $2<\beta<3$ and every $\lambda>0$ there is a sequence $n_j\to\infty$ such that
\[
 \frac{r_{n_j}}{n_j^\beta}\longrightarrow\lambda,
 \qquad \frac{d_{n_j}}{n_j^\beta}\longrightarrow\lambda .
\]
The ring $R$ is normal and standard graded, $\mathfrak p$ has height one, and $\reg_R\mathfrak p^{(n)}=r_n$ for all $n\ge1$. The divisor $B$ is not $\mathbb Q$-Cartier.

\end{theorem}

The fourfold $Y$ is the join of an abelian surface and an elliptic curve. After a shift linear in $n$, a section has bidegree $(s,t)$, where $s$ measures degree on the surface and $t$ on the curve. The nef cone forces $s>\alpha n$ with $\alpha=\sqrt{2}/3$. At the first possible surface degree $s_n=\lfloor\alpha n\rfloor+1$, the least curve degree admitting a section is of order $n^2/(s_n-\alpha n)$. A section in this bidegree gives a minimal generator, and a Koszul complex gives the corresponding upper bound for regularity (Theorem~\ref{pellformula}).

The gap between $\alpha n$ and the next integer determines the growth. Gaps bounded away from zero give quadratic growth. Pell solutions give gaps of order $1/n$ and hence cubic growth. Their multiples realize every intermediate exponent $\beta$ and every positive leading coefficient, since the error is $O(n^2)=o(n^\beta)$ (Theorem~\ref{pellclusters}).

In this example $r_n/n$ tends to infinity. For a homogeneous ideal $I$ in a polynomial ring $S$, Herzog, Hoa and Trung asked whether $\reg_S(I^{(n)})/n$ has a finite limit or even a uniform upper bound \cite[Question~2]{HHT}. We ask whether the ratio can stay bounded on one infinite subsequence and tend to infinity on another.

Over an algebraically closed field $k$, put $C=k[a,b,x,y]$, $S=C[z]$, and set
\[
 Q=(x^3,y^3)\subset C,\qquad f=axy-b(x^2+y^2),\qquad I=QS\cap(f,z).
\]
Here $a,b$ are parameters and $x,y$ are the binary variables. For this pencil of H\`a, Nguyen and Nguyen~\cite{HNN}, H\`a and Trung computed $\reg_S I^{(n)}$ in characteristic zero, with leading term $n^2/4$ \cite[Theorem~1.2]{HT}. The same pencil defines a divisor on a quartic hypersurface. Put $T=k[a,b,x,y,t]$ and $R=k[a,b,x^3,y^3,tx,ty]\subset T$, give the six generators of $R$ degree one, and set $\mathfrak p=(f)T\cap R$.

\begin{theorem}\label{thm:osc}
Suppose $\operatorname{char}k=p>0$ and $p\ne3$. For $(A,J)=(S,I)$ and $(R,\mathfrak p)$, the sequence $\reg_A(J^{(n)})/n$ has finite lower limit and infinite upper limit. There are constants $C_p,c_p>0$ and a common sequence $n_j\to\infty$ such that
\[
 \begin{aligned}
 \reg_S I^{(q)}&\le6q+1,\quad \reg_R\mathfrak p^{(q)}\le C_pq
       &&(q=p^e\ge2),\\
 \min\{\omega(I^{(n_j)}),\omega(\mathfrak p^{(n_j)})\}
       &\ge c_p n_j\log n_j &&(j\ge1).
 \end{aligned}
\]
The ring $R$ is a geometrically integral Gorenstein quartic hypersurface of dimension five, and $\mathfrak p$ is geometrically prime of height one.
\end{theorem}

The positive-characteristic results of Theorems~\ref{thm:osc} and~\ref{intro:pencil} were obtained independently of the characteristic-zero calculation in~\cite{HT}.

At Frobenius orders $q=p^e$, grouping exponents modulo $q$ gives a linear bound. On the second subsequence, vanishing at the two roots of $f$ forces a relation of large degree in the parameters $a,b$. In characteristic two the following sharper estimate gives $\epsilon=1/4$ in \cite[Conjecture~9.3]{HNN}.

\begin{theorem}\label{intro:pencil}
Let $C,S,Q,f,I$ be as above over an algebraically closed field of characteristic $p>0$.
\begin{enumerate}
\item If $p=2$, then for every $q=2^e$, $e\ge0$, and every integer $1\le j\le q$,
\[
 \reg_C\bigl(Q^q+(f^j)\bigr)\le\tfrac{19}{4}q+j,
 \qquad \reg_S I^{(q)}\le\tfrac{23}{4}q+1.
\]
\item If $p=3$, then $\reg_S I^{(n)}=4n+2$ for every $n\ge1$.
\end{enumerate}
The symbolic Rees algebra of $I$ is finitely generated over $S$ if and only if $p=3$.
\end{theorem}

In characteristic two, H\`a, Nguyen and Nguyen obtain a lower bound along $n=3\cdot2^e$ for odd $e\ge3$ \cite[Theorem~6.4 and Remark~9.4]{HNN}. Together with part~(1), this gives
\[
 \limsup_{e\to\infty}\frac{\reg_S I^{(2^e)}}{2^e}
 \ \le\ \frac{23}{4}\ <\ 6\ \le\
 \limsup_{e\to\infty}\frac{\reg_S I^{(3\cdot2^e)}}{3\cdot2^e}.
\]
This proves the nonconvergence conjectured in \cite[Conjecture~1.4]{HNN}. Proposition~\ref{sup-recursion} and Corollary~\ref{sup-growth} give the stronger conclusion that the upper limit is infinite for every prime $p\ne3$.

Placing the two components of $I$ on smooth branches with a common tangent hyperplane gives the same oscillation for a tangent cone. Write $S_+$ for the irrelevant ideal and $\operatorname{gr}_{\m}$ for the associated graded module of the $\m$-adic filtration.

\begin{corollary}\label{intro:tangent}
Over any field $k$, take $S,Q,f,I$ as above, put $J=(f,z)\subset S$, and set
\[
 A=\big(S[u,t]/(t(t-u^2))\big)_{(S_+,u,t)},\qquad
 \m=(S_+,u,t)A,\qquad M=tQA+(t-u^2)JA.
\]
For every $n\ge1$,
\[
 \reg\operatorname{gr}_{\m}(A/M^n)=2n-1+\reg_S I^{(n)}.
\]
If $k$ is algebraically closed of characteristic $p>0$, $p\ne3$, this regularity is at most $8q$ for $n=q=p^e\ge2$ and at least $c_p n_j\log n_j$ for $n=n_j$ as in Theorem~\ref{thm:osc}.
\end{corollary}

Write $\inw_\prec J$ for the initial ideal of $J$ with respect to the term order $\prec$. For the graph ideal of the pencil, a large minimal generator persists at every sufficiently large order.

\begin{theorem}\label{intro:graph}
Let $k$ be algebraically closed of characteristic $p>0$, $p\ne3$, and let $I\subset S$ be the pencil of Theorem~\ref{thm:osc}. Put $L=(I,(x^3+z^3)t-u^4)\subset S[u,t]$. There is a constant $c_p>0$ such that, for every block order $\prec$ comparing the $t$-exponents first,
\[
 \omega\bigl(\inw_\prec(L^n)\bigr)\ge c_p n\log n
 \qquad\text{for all sufficiently large }n.
\]
In particular, $\reg(\inw_\prec(L^n))/n\to\infty$.
\end{theorem}

Theorem~\ref{thm:osc} and Corollary~\ref{intro:tangent} answer Questions~2 and~1 of Herzog, Hoa and Trung \cite{HHT} on the same two subsequences. For Question~3, Theorem~\ref{intro:graph} gives divergence to infinity. Simultaneous oscillation remains open. So does the existence of a geometrically prime ideal in a polynomial ring with finite lower slope and infinite upper slope (Question~\ref{q:polynomial-prime}).

Products of elliptic curves also give examples with a prescribed growth exponent along the full sequence. For a standard graded $k$-algebra $R$, its polynomial presentation is the natural map $\Sym_k(R_1)\twoheadrightarrow R$.

\begin{theorem}\label{intro:exponents}
Let $k$ be algebraically closed of arbitrary characteristic.
\begin{enumerate}
\item For every $r\ge2$ there is a geometrically prime homogeneous ideal $P$ of height $r+1$ in $S=k[x_1,\ldots,x_{3r}]$ such that
\[
 \omega(P^{(n)})\sim\reg_S P^{(n)}\sim n^{2r-2}.
\]
The integral variety $Z=\operatorname{Proj}(S/P)\subset\PP^{3r-1}$ has dimension $2r-2$ and satisfies $\reg\mathcal I_Z^{(n)}\sim n^{\dim Z}$.
\item For every $r\ge3$ there is a geometrically prime height-one ideal $\mathfrak p$ in a normal standard graded $k$-domain $R$ such that $\reg_R\mathfrak p^{(n)}$ and $\omega(\mathfrak p^{(n)})$ both equal $n^{2r-3}+O(n^{2r-4})$. Its inverse image $P$ in the standard polynomial presentation satisfies $\omega(P^{(n)})\ge n^{2r-3}-O(n^{2r-4})$.
\end{enumerate}
\end{theorem}

Part~(1) realizes every positive even exponent. For $r=2$ the surface in $\PP^5$ has quadratic leading coefficient $1$. At a fixed exponent the leading coefficient can also vary or be irrational.

\begin{theorem}\label{intro:coefficients}
\leavevmode
\begin{enumerate}
\item Over every algebraically closed field there is a height-one prime $\mathfrak p$ in a normal standard graded domain $R$ for which the accumulation set of $\reg_R(\mathfrak p^{(n)})/n^4$ is
\[
 \left\{\frac1{81},\frac1{72},\frac1{45},\frac1{18}\right\}.
\]
These limits occur for $n^2\equiv 0,1,4,7\pmod 9$, respectively. For the inverse image $P$ in the polynomial presentation of this example, $\reg(P^{(n)})/n^4\to 1/18$.
\item For every prime $p$ there is a normal standard graded $\overline{\mathbb F}_p$-domain $R$ with a geometrically prime height-one ideal $\mathfrak p$ such that
\[
 \lim_{n\to\infty}\frac{\reg_R(\mathfrak p^{(n)})}{n^2}
 =\lim_{n\to\infty}\frac{\omega(\mathfrak p^{(n)})}{n^2}
 =\frac{p+2+\sqrt{p^2+4p}}{18}.
\]
\end{enumerate}
\end{theorem}

Finite generation of the symbolic Rees algebra gives convergence of normalized regularity for nonzero homogeneous ideals in standard graded domains \cite[Theorem~3.4]{HNN}. For monomial ideals see~\cite{DHNT}. In positive characteristic the hypothesis of Koley and Varbaro's squarefreeness criterion \cite[Theorem~3.13]{KV23} determines the initial ideal of every symbolic power.

\begin{theorem}\label{intro:squarefree}
Let $P$ be a nonzero homogeneous prime of height $h$ in a polynomial ring over a field of characteristic $p>0$. Suppose that some element of $P^{(h)}$ has squarefree leading monomial for a term order $\prec$. Then $\inw_\prec P$ is squarefree and
\[
 \inw_\prec(P^{(n)})=(\inw_\prec P)^{(n)}\qquad(n\ge1).
\]
Both the symbolic Rees algebra and the symbolic associated graded algebra of $P$ are finitely generated.
\end{theorem}

The criterion gives affirmative answers to Questions~3.8 and~5.9 of Pandey, Tarasova and Walther \cite{PTW25}.

\begin{corollary}\label{intro:nullcones}
Over any field $k$, let $P$ be the defining prime of a symplectic nullcone or of the variety of pairs of matrices $(Y,Z)$ of sizes $M\times t$ and $t\times N$ satisfying
\[
 YZ=0,\qquad \rk Y\le r,\qquad \rk Z\le s,
\]
where $0\le r\le\min(M,t)$, $0\le s\le\min(N,t)$, and $r+s\le t$. The symbolic Rees algebra and the symbolic associated graded algebra of $P$ are finitely generated. If $P\ne0$, then
\[
 \lim_{n\to\infty}\frac{\reg(P^{(n)})}{n}
 =\lim_{n\to\infty}\frac{\omega(P^{(n)})}{n}<\infty.
\]
\end{corollary}

Theorem~\ref{split:test} also settles a conjecture of Koley and Kumar \cite[Conjecture~1.1]{KK26}.

\begin{theorem}\label{intro:threshold}
Let $(A,\mathfrak m)$ be an $F$-finite regular local ring of characteristic $p>0$, and let $P$ be a nonzero proper unmixed radical ideal of $A$. If $P$ is symbolic $F$-split, then the symbolic $F$-threshold of $P$ with respect to $\mathfrak m$ equals $\operatorname{ht}P$.
\end{theorem}

\noindent\textit{Organization.}
Sections~\ref{pell-section}--\ref{sec:leading} treat the join and elliptic products (Theorems~\ref{main-spectrum}, \ref{intro:exponents} and~\ref{intro:coefficients}). Section~\ref{sec:pencil} proves Theorems~\ref{thm:osc}--\ref{intro:pencil} and Corollary~\ref{intro:tangent}. Section~\ref{sec:split} treats finite generation and symbolic $F$-thresholds (\ref{intro:squarefree}--\ref{intro:threshold}). Section~\ref{applications} proves Theorem~\ref{intro:graph}.

\noindent\textit{Notation.}
Let $I$ be a homogeneous ideal in a standard graded $k$-algebra $R$. We write $I^n$ for its ordinary power and $I^{(n)}$ for its symbolic power, taken with respect to the minimal primes of $I$:
\[
 I^{(0)}=R,\qquad I^{(n)}=\bigcap_{P\in\operatorname{Min}_R(R/I)}(I^nR_P\cap R)\quad(n\ge1).
\]
In characteristic $p>0$, $I^{[q]}=(g^q:g\in I)$ denotes the Frobenius power for $q=p^e$.

Put $R_+=\bigoplus_{d>0}R_d$. For a graded module $N$, set $\End N=\sup\{d:N_d\ne0\}$ in total degree, with $\End 0=-\infty$. For a finite graded $R$-module $M$, the largest degree of a minimal homogeneous generator is $\omega(M)=\End(M/R_+M)$, and its Castelnuovo--Mumford regularity is $\reg_R M=\max_i\{\End H^i_{R_+}(M)+i\}$. For a coherent sheaf $\mathcal F$ on a projective variety $Y$ with very ample divisor $H$, $\reg_H\mathcal F$ is the least $m$, when it exists, such that $H^i(Y,\mathcal F((m-i)H))=0$ for every $i>0$.

\section{A divisor on a projective join}\label{pell-section}
\subsection{Sections of a divisor ideal}
Let $V=\prod_{i=1}^r A_i$ over an algebraically closed field, where each $A_i$ is a product of elliptic curves and $\dim V\ge2$. Let $H_i$ be an external product of polarizations of degrees at least three. We use additive notation and omit pullbacks. Put $R(A,H)=\bigoplus_{d\ge0}H^0(A,dH)$. Projective normality of the elliptic embeddings and their Segre products makes $R=\bigotimes_i R(A_i,H_i)$ normal and standard graded in total degree.

Fix a line bundle $L$ on $V$. For $m_i\gg0$, Bertini gives a smooth integral divisor $D\in|\sum_i m_iH_i-L|$. Let $\mathfrak p\subset R$ define its multicone and write $|\mathbf d|=\sum_i d_i$ for total degree. Where all coordinate blocks are nonzero, the ambient multicone is a torus bundle over $V$. There $\mathfrak p^{(n)}$ records vanishing to order at least $n$ along the inverse image of $D$. Thus $[\mathfrak p^{(n)}]_{\mathbf d}=H^0(V,\sum_i d_iH_i-nD)$ for $\mathbf d\ge0$.

Set $\mathcal L_n(\mathbf s)=nL+\sum_i s_iH_i$ and $M_n=\bigoplus_{\mathbf s\in\mathbb Z^r}H^0(V,\mathcal L_n(\mathbf s))$. In our constructions a section requires every $s_i\ge1$ when $n\ge1$. Thus
\begin{equation}\label{eq:section-module}
 \mathfrak p^{(n)}\simeq M_n(-n\mathbf m).
\end{equation}
If $(M_n)_{\mathbf s-\mathbf e_i}=0$ for every standard basis vector $\mathbf e_i$, each nonzero section in $(M_n)_{\mathbf s}$ is a minimal generator. For surjectivity of multiplication maps under multigraded regularity hypotheses, see \cite[Theorem~2.1]{HSS06}.

\subsection{The join and its nef cone}
Elliptic curves have furnished examples of non-Noetherian symbolic Rees algebras \cite{Ree58} and of irrational slopes for saturated powers \cite[Example~4.4]{CHT}. Here we use an isogeny to give the nef cone an irrational boundary slope. Let $\varphi:E_2\to E_1$ be an isogeny of nonsquare degree $b>1$. Put $A=E_1\times E_2$, $E_3=E_2$, $X=A\times E_3$. Degree-$d$ polarizations ($d\ge3$) induce $H_A,H_B$ on $A,E_3$. Their join is the fourfold $Y=\operatorname{Proj}(R(A,H_A)\otimes R(E_3,H_B))$.

For an elliptic curve $E$ with origin $O$ and diagonal $\Delta\subset E\times E$, write $\mathscr P=\OO(\Delta-E\times O-O\times E)$ for its normalized Poincar\'e bundle. Let $L$ be the sum of the Poincar\'e bundles on the two adjacent pairs, pulling the first back by $1\times\varphi$. Choose $D\in|m_1H_A+m_2H_B-L|$ as above. The lines in $\OO_X(-H_A)\oplus\OO_X(-H_B)$ parametrize the join. Off the endpoint sections the two blocks recover the point of $X$. The lines over $D$ sweep out $B$. The numerical class of $nL+sH_A+tH_B$ has matrix
\begin{equation}\label{pell-matrix}
 A_n(s,t)=\begin{pmatrix}ds&-\sqrt b\,n&0\\-\sqrt b\,n&ds&-n\\0&-n&dt\end{pmatrix}.
\end{equation}
After pullback by $\varphi$ the first two entries are $dbs,-bn$ on $E_2^3$. Scaling the first coordinate by $1/\sqrt b$ gives \eqref{pell-matrix}. Set
\begin{equation}\label{pell-Un}
 \alpha=\frac{\sqrt b}{d},\quad s_n=\lfloor\alpha n\rfloor+1,
 \quad \Delta_n=d^2s_n^2-bn^2,\quad U_n=\frac{n^2s_n}{\Delta_n}.
\end{equation}
\begin{theorem}\label{pellformula}
The divisor ideal $\mathfrak p$ on the join satisfies
\[
 U_n-Cn\leq\omega(\mathfrak p^{(n)})\leq\reg_R(\mathfrak p^{(n)})
 \leq U_n+O(n^2),
\]
where $cn^2\le U_n\le Cn^3$ for constants $c,C>0$ independent of $n$. The module $M_n$ has a minimal generator of bidegree $(s_n,t_n)$ with $U_n\le t_n\le U_n+1$.
\end{theorem}
\begin{proof}
Effective divisors on an abelian variety are nef. After pullback to $E_2^3$, elliptic subgroups test the form on integral vectors, so a section requires $A_n(s,t)\succeq0$. If $A_n(s,t)\succ0$, rational diagonalization and clearing denominators give an isogeny pulling the class back to a product of positive classes. The bundle is ample, has sections and has no higher cohomology \cite{MumAb}.

The leading $2\times2$ block requires $s\ge\alpha n$, strictly since $\alpha$ is irrational. Its Schur complement gives $t\ge T_n(s)=n^2s/(d^2s^2-bn^2)$, with ampleness for strict inequality. Since $T_n$ decreases, its maximum occurs at $s_n$. The first section there has $U_n\le t_n\le\lfloor U_n\rfloor+1$. Both predecessor bidegrees have zero sections, so any nonzero section in $(s_n,t_n)$ gives a minimal generator of total degree $s_n+t_n+n(m_1+m_2)$.

Let $W_A=H^0(A,H_A)$ and $W_B=H^0(E_3,H_B)$, with dimensions $e_A$ and $e_B$, and put $S=\Sym(W_A\oplus W_B)$. In bidegree $(s,t)$ the Koszul complex computing $\operatorname{Tor}^S(k,M_n)$ has terms
\[
 \bigwedge^i W_A\otimes\bigwedge^j W_B
     \otimes H^0\big(X,\mathcal L_n(s-i,t-j)\big),
 \qquad 0\le i\le e_A,\quad 0\le j\le e_B .
\]
On each factor the coordinate sections have no common zero, so their sheaf Koszul complex is exact. A row or column of ample twists has no higher cohomology termwise and remains exact on global sections. For a similar bidegree argument on $\PP^1\times\PP^1$, see \cite{CDS07}.

If $t>U_n+e_B$, a column is zero for $s-i<s_n$ and otherwise consists of ample twists since $t-j>U_n\ge T_n(s-i)$. Put $V_n=\alpha n+n^2/d^2$. For $s>V_n+e_A$ fix $t'=t-j$. If $t'\le0$, the last diagonal entry and the adjacent $-n$ preclude semidefiniteness. If $t'\ge1$, eliminating that entry leaves diagonal entries $d(s-i)$ and $d(s-i)-n^2/(dt')$, both larger than $\sqrt b\,n$. Each row is therefore zero or exact. It follows that the Koszul homology is supported in total degrees at most $U_n+V_n+e_A+e_B$. This bounds $\reg_S M_n$, which equals $\reg_R M_n$ since $S_+R=R_+$. The shift in \eqref{eq:section-module} adds $n(m_1+m_2)$. Finally $s_n\asymp n$ and $1\le\Delta_n=(ds_n-\sqrt b\,n)(ds_n+\sqrt b\,n)\le Cn$, which gives the two bounds on $U_n$.
\end{proof}

\subsection{Accumulation exponents}\label{pell-spectrum}
Successive Pell solutions and their multiples give the subsequences of Theorem~\ref{main-spectrum}. For a related use of Pell equations to compute Seshadri constants on abelian surfaces, see Bauer \cite[Theorem~6.1]{Bau99}.
\begin{theorem}\label{pellclusters}
Suppose $d^2-by_0^2=1$ with $d\ge3$ and $y_0$ a positive integer. For the divisor prime $\mathfrak p$ on the join fix $F\in\{\reg_R,\omega\}$ and put $F_n=F(\mathfrak p^{(n)})$. The accumulation set of $\log F_n/\log n$ is $[2,3]$. At the cubic scale the accumulation set of $F_n/n^3$ is
\begin{equation}\label{pell-cluster-set}
 \{0\}\ \cup\ \left\{\frac{\alpha}{D}:D\in\mathbb N_{>0},\
 \exists x,y\in\mathbb N,\ d\mid x,\ x^2-by^2=D\right\}.
\end{equation}
For $2<\beta<3$, the lower and upper limits of $F_n/n^\beta$ are $0$ and $+\infty$. For each such $\beta$ and each $\lambda>0$, there is a sequence $n_j\to\infty$ along which $F_{n_j}/n_j^\beta\to\lambda$ for both choices of $F$.
\end{theorem}
\begin{proof}
Write $x_j+y_j\sqrt b=(d+y_0\sqrt b)^{2j+1}$. Its norm is one, and each term in the rational part contains a factor $d$. Since $0<x_j-\sqrt b\,y_j=1/(x_j+\sqrt b\,y_j)$, we have $s_{y_j}=x_j/d$ and $\Delta_{y_j}=1$. Theorem~\ref{pellformula} gives cubic growth with coefficient $\alpha$ on this sequence.

If $k_j=o(y_j)$ are positive integers, then $k_j(x_j-\sqrt b\,y_j)\to0$. For $n_j=k_jy_j$ we get $s_{n_j}=k_jx_j/d$, $\Delta_{n_j}=k_j^2$ and $U_{n_j}\sim\alpha k_j y_j^3$. For $2<\beta<3$ choose
\[
 \theta=\frac{3-\beta}{\beta-1}\in(0,1),\qquad
 k_j=\left\lfloor (\alpha/\lambda)^{1/(\beta-1)}y_j^\theta\right\rfloor.
\]
Then $U_{n_j}/n_j^\beta\to\lambda$ and $n_j^2=o(n_j^\beta)$. Since $\alpha$ is irrational, $\{\alpha n\}\le1/2$ infinitely often. There $\Delta_n\asymp n$ and both invariants have quadratic order. Theorem~\ref{pellformula} excludes exponents outside $[2,3]$, and the quadratic and cubic sequences give the two limits at each interior scale.

At the cubic scale both invariants divided by $n^3$ equal $\alpha/\Delta_n+o(1)$. A positive accumulation value thus requires $\Delta_n=D$ on a subsequence. Conversely multiply a solution $x+y\sqrt b$ of norm $D$ with $d\mid x$ by successive powers of a Pell unit $>1$ congruent to $1$ modulo $d$; such a unit exists by finiteness of the unit group modulo $d$. The norm and congruence persist, and $x-\sqrt b\,y\to0$, so $x/d=s_y$ eventually. This gives \eqref{pell-cluster-set}, including zero from the quadratic sequence. Take $(b,d,y_0)=(2,3,2)$ in Theorem~\ref{main-spectrum}, using relative Frobenius in characteristic two and a cyclic quotient of order two otherwise.
\end{proof}

\begin{proof}[The divisor on the projective join in Theorem~\ref{main-spectrum}]
Since $R$ is normal, the divisorial ideal $\mathfrak p^{(n)}$ is reflexive. It therefore has depth at least two at the vertex of $\operatorname{Spec}R$. Its valuation condition on each projective chart defines $\mathcal O_Y(-nB)$. Serre--Grothendieck correspondence therefore gives the claimed equality of regularities for $H=\mathcal O_Y(1)$. If $mB$ were Cartier, take $a$ with $aH-mB$ ample. Serre vanishing applied to $\mathcal O_Y(-iH)$ for $1\le i\le4$ gives $\reg_H\mathcal O_Y(-qmB)\le aq$ for $q\gg0$, contradicting the quadratic lower bound.
\end{proof}

\section{Divisors on elliptic products}\label{ellipticchains}
On the join, the determinant $\Delta_n$ varies with $n$. To obtain the same growth exponent at every order, we choose multidegrees for which the relevant principal minor has determinant one. A single chain of elliptic curves then gives the even exponents in Theorem~\ref{intro:exponents}. Three chains sharing the same multidegrees give determinant $n$ and the odd exponents.

Work over an algebraically closed field. Give each elliptic factor the polarization $h=\OO_E(3O)$. The polarizations $H_i$ embed $V$ in a product of projective spaces, denoted by $Y$ in this section. Let $S$ be its multigraded polynomial ring. Let $P\subset S$ define the multicone over $D$. Its image under restriction $S\twoheadrightarrow R$ is the divisor prime $\mathfrak p$ of \eqref{eq:section-module}. For $\mathbf d\ge0$ we have
$[P^{(n)}]_{\mathbf d}=H^0(Y,\mathcal I_D^n(\mathbf d))$.
Indeed, the smooth center is regularly embedded on each multicone chart. Its associated graded algebra is locally polynomial over the integral center, so the powers of its ideal are primary there.

\begin{lemma}\label{grouped-lift}
Assume $H^0(\mathcal L_n(\mathbf s))\ne0$ implies $s_i\ge1$ for all $i$. One can choose $\mathbf m$ so that $P^{(n)}\to M_n(-n\mathbf m)$ is surjective for every $n\ge1$. If each $A_i$ is a plane cubic with equation $F_i$, put $J=(F_1,\ldots,F_r)$ and filter $P^{(n)}$ by $\mathcal F^j=P^{(n)}\cap J^j$ for $0\le j\le n$. Then $\mathcal F^0=P^{(n)}$, $\mathcal F^n=J^n$, and
\begin{equation}\label{chain-filtration}
 \mathcal F^j/\mathcal F^{j+1}\ \simeq\
 \bigoplus_{|\mathbf u|=j} M_{n-j}(-(n-j)\mathbf m-3\mathbf u)
 \qquad(0\le j<n).
\end{equation}
\end{lemma}
\begin{proof}
Write $\mathcal I,\mathcal J$ for the ideal sheaves of $V,D$ in $Y$, and $N^*_{V/Y}=\mathcal I/\mathcal I^2$ for the conormal bundle. In local parameters the quotients of the filtration $\mathcal I^j\mathcal J^{n-j}$ for $j<n$ are $\Sym^jN^*_{V/Y}\otimes\mathcal O_V(-(n-j)D)$. At twist $n\mathbf m+\mathbf s$ the line bundle in the $j$th quotient has class
\[
 (1-j/n)\mathcal L_n(\mathbf s)+(j/n)\sum_i s_iH_i+j\sum_i m_iH_i .
\]
If the restriction target has a nonzero section, the first two terms are nef. The exact sequences of the filtration lift the section once higher cohomology vanishes for the quotients with $0<j<n$ and for the last term $\mathcal I^n$.

We choose $\mathbf m$ uniformly in $n$. On $\pi:\mathbb P(N^*_{V/Y})\to V$, choose $c$ so that $A=\mathcal O(1)\otimes\pi^*\mathcal O_V(c\sum_i H_i)$ is ample. For $m_i\ge c$, the line bundle computing the $j$th quotient is $A^j$ tensored with a nef line bundle. Fujita vanishing and the projective bundle formula therefore give a single bound $j_0$ that works for all $j\ge j_0$, all $n>j$, and all such nef factors \cite{Keeler,Kcorr}.

For $1\le j<j_0$, apply Fujita vanishing on $V$ to the finitely many sheaves $\Sym^jN^*_{V/Y}$. A single increase of $\min_i m_i$ suffices for these $j$. It remains to treat $\mathcal I^n$. By eventual linearity of total regularity, each coordinate shift in a minimal resolution of the ordinary $n$th power of the multihomogeneous ideal of $V$ is at most $Cn$ for a constant $C$ independent of $n$ \cite{CHT,Kod}. Taking every $m_i\ge C$ as well makes all coordinate twists in the resolution nonnegative, since $s_i\ge1$. Its terms have no higher cohomology on $Y$, as required.

For plane cubics the coordinate shifts for $J^n$ are at most $3n$: substitute $T_i=F_i$ in the Taylor resolution of $(T_1,\ldots,T_r)^n$. This substitution is flat since each variable block is torsion free over $k[F_i]$. Moreover $\operatorname{gr}_J S=(S/J)[\overline F_1,\ldots,\overline F_r]$. At the generic point of $D$, expand in the parameters $F_i$ and a local equation of $D$ on $V$. Every coefficient of $F^{\mathbf u}$ for $|\mathbf u|=j$ in $J^j\cap P^{(n)}$ vanishes to order $n-j$ on $D$. Conversely, lift each coefficient by restriction at order $n-j$ and multiply by $F^{\mathbf u}$. The monomials $\overline F^{\mathbf u}$ are independent over $S/J$, so this gives precisely \eqref{chain-filtration}. Finally $J^n\subset P^n\subset P^{(n)}$.
\end{proof}

In particular, the boundary generator on the join in Theorem~\ref{pellformula} lifts to a minimal generator of $P^{(n)}$ by Lemma~\ref{grouped-lift}.

\subsection{A divisor on a product of two curves}\label{sec:surface-case}
For an isogeny $\varphi:E_2\to E_1$ of degree $N$ take $L=(1\times\varphi)^*\mathscr P$. If the polarization degrees are $d_1,d_2\ge3$, then $L^2=-2N$, $H_1H_2=d_1d_2$ and $H_iL=0$. Put $c=N/(d_1d_2)$. Nefness gives $s,t\ge0$ on the fibers and $st\ge cn^2$ by self-intersection, hence $s,t>0$. Strict inequality in the positive quadrant gives ampleness by the Hodge index theorem and Nakai--Moishezon, since curves on an abelian surface have nonnegative square. At $s=1$ the first $t$ admitting a section lies in $[cn^2,\lfloor cn^2\rfloor+1]$ and gives a minimal generator.

The following bound also applies in Section~\ref{sec:irr-compact}. If the two spaces of coordinate sections have dimensions $e_1,e_2$, take $s+t>cn^2+e_1+e_2+1$. For $s>e_1$, $t>e_2$, the product of the shifted coordinates is at least $(s-e_1)(t-e_2)\ge s+t-e_1-e_2-1>cn^2$. All Koszul terms are ample. If $s\le e_1$, then $t-e_2>cn^2$. Each column with fixed shifted first coordinate is zero or consists of ample terms; for $t\le e_2$ use rows instead. The exactness test in Theorem~\ref{pellformula} gives $\reg M_n\le cn^2+e_1+e_2+1$. For plane cubics $e_1=e_2=3$, so \eqref{chain-filtration} gives
\[
 cn^2+(m_1+m_2)n+1\le\omega(P^{(n)})\le\reg P^{(n)}
 \le cn^2+(m_1+m_2)n+7
\]
on increasing the fixed $m_i$ if necessary (the coordinate-shift bound above gives $\reg J^n\le6n$). Taking $\varphi=[3]$ gives $c=1$.

In the normal section ring the same bounds give quadratic coefficient $N/(d_1d_2)$ for both invariants. Every positive rational $a/b$ occurs: take $N=9a$, $d_1=3b$, $d_2=3$. Isogenies of degree $N$ exist by combining a cyclic quotient of degree prime to the characteristic with a power of relative Frobenius.

\subsection{Chains of elliptic curves and the nef cone}\label{sec:chains}
Let $p_1,p_2:E^2\to E$ be the projections and $\delta_E:E^2\to E$ the difference map. The identity $3\mathscr P=\delta_E^*h-p_1^*h-p_2^*h$ follows from the theorem of the cube \cite{MumAb}. We represent $\mathcal L_n(\mathbf s)$ by a tridiagonal symmetric matrix $A_r(n,\mathbf s)$ with diagonal entries $s_i$ and neighboring entries $-n$, where $L=3\sum_{i<r}\mathscr P_{i,i+1}$ and $\mathscr P_{i,i+1}$ is the pullback from the $i$th and $(i+1)$st factors of $E^r$. As in the proof of Theorem~\ref{pellformula}, effectivity implies positive semidefiniteness, and positive definiteness gives sections and vanishing of higher cohomology. Every semidefinite completion has strictly positive diagonal entries.

For even exponents we use this chain on $E^r$. For odd exponents ($r\ge3$) use three disjoint chains
\begin{align*}
 A&=A_r(n,s_1,\ldots,s_r),\\
 B'&=A_{r-1}(n,s_1-n,s_2,\ldots,s_{r-1}),\\
 C'&=A_{r-1}(n,s_2,\ldots,s_{r-1},s_r-n).
\end{align*}
Coordinates bearing the same $s_i$ form the group $A_i$. The diagonal corrections in $B',C'$ come from negative polarizations in $L$. The line bundle is the external product over the disjoint chains. Set $\delta=1$ for one chain and $\delta=n$ for three.

For example, when $r=3$, fixing $(s_1,s_2)=(n^2+\delta,1)$ gives determinant $\delta$ and threshold $s_3\ge n^2+n^4/\delta$.

Set $S_0=0$, $S_l=1+n^2+\cdots+n^{2(l-1)}$ and $T_l=n^2 S_{l-1}$. Two facts control all integer slices. In a semidefinite chain every proper contiguous principal block is positive definite: a null vector extended by zero would be annihilated by the full matrix, and the adjacent outside equation forces successive boundary entries of the vector to vanish. Deleting row and column $i$ leaves blocks on the left and right. The Schur threshold for $s_i$ is $n^2$ times the sum of their adjacent inverse diagonal entries. For a positive definite integral block $D$ of length $l\ge2$ either endpoint inverse entry satisfies
\begin{equation}\label{inv}
 (D^{-1})_{ee}\le S_{l-1}+n^{2(l-1)}/\det D\le S_l .
\end{equation}
Indeed, writing $D_{a,b}$ for the determinant of the principal block on indices $a,\ldots,b$ and assigning the empty block determinant one, the Desnanot--Jacobi identity \cite[(2.16)]{Kra99} gives $D_{1,l-1}D_{2,l}-D_{1,l}D_{2,l-1}=n^{2(l-1)}$. Divide by $D_{1,l}D_{2,l}$ and use $D_{2,l}\ge1$. Induction starts with the one-entry inverse at most one. Hence every threshold in a length-$l$ chain is at most $T_l$ and an interior threshold at most $2T_{l-1}$.

\begin{proof}[Proof of Theorem~\ref{intro:exponents}] The surface case gives the first assertion for $r=2$. For $r\ge3$ fix the first $k=r-1$ diagonal entries of $A$ so its leading block has form
\[
 \delta x_1^2+\sum_{i=1}^{k-1}(x_{i+1}-nx_i)^2 .
\]
The coordinates $x_1,w_i=x_{i+1}-nx_i$ are unimodular. Since $x_k=n^{k-1}x_1+\sum_{i<k}n^{k-1-i}w_i$, the exact endpoint threshold is
\begin{equation}\label{threshold}
 W_\delta=n^{2r-2}/\delta+T_{r-1}.
\end{equation}
For the three chains, the auxiliary block $B'$ is the sum of the squares $(x_{i+1}-nx_i)^2$. Define $\psi:E^k\to E^{k-1}$ by $\psi(x)_i=x_{i+1}-[n]x_i$. For our symmetric $h=\OO_E(3O)$ and normalized Poincar\'e bundle, the theorem of the cube identifies the actual line bundle of $B'$ with $\psi^*(h^{\boxtimes(k-1)})$. Indeed each difference map contributes the two diagonal terms $n^2,1$ and the neighboring entry $-n$. Solving the difference equations successively shows that $\psi$ is surjective. Its pullback therefore has a nonzero section. The threshold in $C'$ is $n+T_{r-1}\le W_\delta$. Thus the first integer last coordinate with sections lies in $[W_\delta,W_\delta+1]$ in both constructions. Reducing an earlier coordinate by one destroys effectivity. For $\delta=1$, each inverse diagonal entry of the leading block is at least one by the integral change of basis, so the modified block is no longer positive definite. For $\delta=n$, test the modified $B'$ on $(1,n,\ldots,n^{k-1})$ in its old kernel. The vanishing in every predecessor multidegree thus gives a minimal generator of $M_n$ at this boundary.

For the upper bound, fix the exterior degrees outside group $i$ in the Koszul complex of the coordinate sections. Each coordinate shifts by at most a constant $c$. If there is no semidefinite completion, every section space in this slice vanishes. Otherwise the deleted blocks of the chains through $i$ are positive definite. By K\"unneth, the chains missing $i$ contribute a fixed tensor factor of global sections. It therefore suffices that every shifted term on the chains through $i$ be ample: the Koszul argument of Theorem~\ref{pellformula} then gives exact slices and vanishing of Tor.

With these exterior degrees fixed, every shorter chain has threshold at most $n+2T_{r-1}$, including the diagonal corrections. In $A$ an interior threshold is at most $2T_{r-1}$. At an endpoint the deleted block has determinant at least $\delta$. For three chains this follows by writing the block as the opposite auxiliary chain plus $n$ times a diagonal matrix unit: the auxiliary chain is semidefinite and the complementary minor is a positive integer. Thus \eqref{inv} bounds the endpoint threshold by $W_\delta$, including after fixing the other exterior shifts. Set
$K=2T_{r-1}+2n^2+n+2c+10 $.
If two coordinates exceed $K$, test any one of them. At an endpoint the deleted block $D$ contains the other large coordinate, with shifted value $v>K-c$. Removing its row and column splits $D$ into adjacent blocks $D_L,D_R$. If $\tau$ is the Schur threshold at that coordinate, then
$\det D=(\det D_L)(\det D_R)(v-\tau)$.
Both block determinants are positive integers, with value one for an empty block. Since $\tau\le T_{r-1}$, it follows that $\det D>n^2$. Formula~\eqref{inv} now lowers the endpoint threshold to $T_{r-1}+n^{2r-4}\le2T_{r-1}$. All tested terms are ample on the affected chains. If only one coordinate exceeds $K$, testing that coordinate suffices once it exceeds $W_\delta+K+c$. It follows that every Tor group vanishes above total degree $W_\delta+(r+1)K+2c$. Since $K=O_r(n^{2r-4})$, the upper and lower estimates prove
\[
 F(M_n)=n^{2r-2}/\delta+O_r(n^{2r-4}),\qquad F\in\{\omega,\reg\},\quad r\ge3,
\]
as $n$ tends to infinity. By \eqref{eq:section-module}, passing to $\mathfrak p^{(n)}$ adds $n|\mathbf m|$ to both invariants.

To pass to $P^{(n)}$, lift the boundary section at the first admissible last coordinate in \eqref{threshold} along the surjection of Lemma~\ref{grouped-lift}. The section has nonzero class in $M_n/R_+M_n$ because every predecessor section space vanishes. Its lift therefore has nonzero class in $P^{(n)}/S_+P^{(n)}$. This gives the lower bound for $\omega(P^{(n)})$ in both constructions.

For the upper bound in part~(1), use the single-chain filtration \eqref{chain-filtration}. Each quotient at level $j<n$ is a sum of copies of $M_{n-j}$ with total shift $(n-j)|\mathbf m|+3j=O(n)$, uniformly in $j$. Since $(n-j)^{2r-2}\le n^{2r-2}$ and the last term $J^n$ has regularity $O(n)$, the filtration exact sequences give $\reg_S P^{(n)}\le n^{2r-2}+O_r(n^{2r-4})$ for $r\ge3$.

In the single-chain construction the dense torus bundle over $D$ has dimension $2r-1$, hence $\operatorname{ht}P=r+1$. Geometric primality follows since $k$ is algebraically closed.

For the geometric assertion in (1), take $Z=\operatorname{Proj}(S/P)$ for the prime just constructed. Its dimension is $3r-1-(r+1)=2r-2$. A linear form outside $P$ is a nonzerodivisor modulo the primary ideal $P^{(n)}$, so $P^{(n)}$ is saturated. Its sheafification is $\mathcal I_Z^{(n)}$ since both are defined on each chart by contraction from the generic point of $Z$. Saturation identifies the module and sheaf regularities, giving the symbolic estimate.
\end{proof}

\begin{corollary}\label{cor:niu}
For the subvariety $Z$ of Theorem~\ref{intro:exponents}(1) over $\mathbb C$, the ordinary powers satisfy $\reg\mathcal I_Z^n=n\,s(\mathcal I_Z)+O(1)$.
\end{corollary}
\begin{proof}
Apply \cite[Theorem~2.4]{Niu} to $\mathcal I_Z$.
\end{proof}

\subsection{Bounds in a fixed number of variables}\label{sec:ambient-growth}
For a homogeneous ideal $I$ in a standard polynomial ring $S$, the dimension of $I^{(n)}/S_+I^{(n)}$ counts minimal generators \cite{DM21}, and its largest nonzero degree is $\omega(I^{(n)})$. Asgharzadeh bounded this degree by elimination \cite[Proposition~5.2]{Asg26}. We use elimination to bound regularity in a fixed number of variables.
Fix an algebraically closed field $k$ and put $S_d=k[x_1,\ldots,x_d]$. For $F=\reg$ or $\omega$ and a nonzero proper homogeneous prime $P\subset S_d$, let $\overline\gamma_F(P)$ be the upper limit of $\log\max\{1,F(P^{(n)})\}/\log n$ as $n\to\infty$. Set $\alpha(d)=\sup_P\overline\gamma_{\rm reg}(P)$.

\begin{proposition}\label{prop:ambient-growth}
For every $d\ge2$ and every nonzero proper homogeneous prime $P\subset S_d$ there is a constant $C_P$ such that
$\reg_{S_d}(P^{(n)})\le C_P n^{2^d}\qquad(n\ge1)$.
For $d\ge6$ one has $2\lfloor d/3\rfloor-2\le\alpha(d)\le 2^d$. The same two bounds hold for the supremum defined with $\overline\gamma_\omega$.
\end{proposition}
\begin{proof}
By Brodmann's theorem \cite{Brod}, only finitely many embedded primes occur among the powers of a homogeneous ideal $I$. Their intersection contains a homogeneous $g$ outside every minimal prime $P_i$: for each $i$ take a homogeneous element of the intersection outside $P_i$, multiply it by one element of $P_j\setminus P_i$ for each $j\ne i$, raise the products to a common degree and add. Choose the factors homogeneous, and take $g=1$ if there are no embedded primes. Contraction from $D(g)$ gives $I^{(n)}=I^n:g^\infty$.

Thus $P^{(n)}=(P^n,1-tg)S_d[t]\cap S_d$. The input degrees are $O_P(n)$ in $d+1$ variables, so the elimination basis has degrees at most $B_n=O_P(n^{2^d})$ by \cite[Theorem~4.4]{HPS}. Least common multiples of its initial generators in $S_d$ have degree at most $dB_n$. The Taylor resolution and flat degeneration give the upper bound. For the lower bound, extend the prime of Theorem~\ref{intro:exponents}(1) with $r=\lfloor d/3\rfloor$ to $S_d$. Polynomial extension preserves primariness and minimal resolutions.

\end{proof}
\begin{corollary}\label{small-d}
For $1\le d\le4$ the two suprema are one. For $d\ge5$ both are at least two.
\end{corollary}
\begin{proof}
A homogeneous prime of height one in a polynomial ring is principal. If its height is at least two and $d\le4$, put $T=P^{(n)}/P^n$. Its support has dimension at most one since it vanishes at the generic point of $V(P)$. Hence $H^i_{S_+}(S/P^n)\to H^i_{S_+}(S/P^{(n)})$ is surjective for $i\ge1$. For $P\ne S_+$ the target has no zeroth local cohomology; for $P=S_+$ the powers agree. Consequently $\reg P^{(n)}\le\reg P^n=O_P(n)$, the bound also used in low dimension in \cite{HHT}. Linear principal ideals attain exponent one. In five variables \cite[Theorem~1.4]{HT} gives quadratic growth for both invariants. Polynomial extension proves the assertion for larger $d$.
\end{proof}

\begin{proposition}
Let $S=k[x_1,\ldots,x_d]$ with $d\ge2$. For a fixed nonzero proper homogeneous ideal $J$ one has
$\reg\bigl(\inw_\prec(J^n)\bigr)=O_J(n^{2^{d-2}})$
uniformly in the term order $\prec$. For a fixed proper ideal $M$ of $S_{S_+}$, with maximal ideal $\m$, both $\reg(\operatorname{gr}_{\m}(S_{S_+}/M^n))$ and the Artin--Rees number of $M^n$ for the $\m$-adic filtration are $O_M(n^{2^{d-1}})$.
\end{proposition}
\begin{proof}
Field extension preserves a reduced Gr\"obner basis, so we may assume $k$ infinite. For homogeneous input of degree at most $b$ in $d$ variables, \cite[Theorem~4.3]{HPS} bounds the basis degrees by $O_d(b^{2^{d-2}})$. For $J^n$ take $b=O_J(n)$ and apply the preceding Taylor bound.

For $M\ne0$, choose a polynomial ideal $J_0$ extending to $M$. Homogenize generators of $J_0^n$ of degrees $O(n)$ using $u$, and order monomials by $u$-exponent first. For a homogeneous polynomial, its leading monomial at $u=1$ is the leading monomial of its lowest-degree form. Conversely, the homogenization of each element of $J_0^n$ belongs to the homogenized generator ideal after multiplication by a power of $u$. Thus its Gr\"obner basis projects to generators of the initial ideal of the form ideal: a nonzero homogeneous combination of lowest-degree forms lifts in that degree. Local denominators only rescale lowest forms. The bound in $d+1$ variables and the Taylor bound give $O(n^{2^{d-1}})$ for the associated graded quotient. The maximal generator degree of the form ideal bounds the Artin--Rees number \cite[Proposition~2.1]{HWY}. The case $M=0$ is immediate.
\end{proof}

\section{Leading coefficients on elliptic products}\label{sec:leading}
On a product of three elliptic curves the first admissible multidegree determines the coefficient of $n^4$. For polarizations of degree $d$, this coefficient depends on $n$ modulo $d^2$. For periodic error terms in the regularity of fat points in weighted projective planes, see~\cite{CK}.

\subsection{Periodic leading coefficients in the quartic scale}
\begin{theorem}\label{quarticosc}
For every $d\geq3$, over an algebraically closed field of arbitrary characteristic, there is a height-one geometrically prime ideal $\mathfrak p$ in a normal standard graded domain for which
\[
 \reg_R(\mathfrak p^{(n)})=\omega(\mathfrak p^{(n)})+O(n^2)
 =\frac{n^4}{d^2\delta_{d,n}}+O(n^2),\qquad
 \delta_{d,n}=d^2(\lfloor n^2/d^2\rfloor+1)-n^2.
\]
If $d$ is prime and $d\equiv1\pmod4$, the ratio of the largest to the smallest accumulation value is $d^2$.
\end{theorem}
\begin{proof}
Use three elliptic factors with polarizations of degree $d$, and Poincar\'e couplings with numerical matrix
\[
 \begin{pmatrix}ds&-n&0\\-n&dt&-n\\0&-n&du\end{pmatrix}.
\]
A nonzero section requires the displayed matrix to be positive semidefinite. Every proper contiguous principal block is positive definite by the null-vector argument of Section~\ref{ellipticchains}. In particular $s,t,u\geq1$ and $d^2st-n^2\geq\delta_{d,n}>0$. The threshold in $u$ is $n^2s/(d^2st-n^2)$. With $t=1$, $s=\lfloor n^2/d^2\rfloor+1$ this is exactly
\[
 U_n=\frac{n^4}{d^2\delta_{d,n}}+\frac{n^2}{d^2}.
\]
Decreasing $s$ or $t$ rules out a semidefinite completion. The first integer $u$ admitting a section lies in $[U_n,U_n+1]$. This proves the lower bound for $M_n$. For general fixed $s,t$ admitting a completion the threshold is
\[
 \frac{n^2}{d^2t}+\frac{n^4}{d^2t(d^2st-n^2)}\leq U_n.
\]
The same is true for the other end. The middle threshold is $(n^2/d^2)(1/s+1/u)\le2n^2/d^2$. When the shifted value at the opposite end satisfies $s>2n^2/d^2$, every admissible integer $t\ge1$ gives $d^2st-n^2>d^2st/2$. The threshold at $u$ is then less than $2n^2/(d^2t)\le2n^2/d^2$. Thus at total degree $>U_n+C n^2+C$, either there is a unique large end whose shifted coordinate exceeds $U_n$, or a large middle coordinate, or two large ends whose thresholds are only quadratic. Fix the exterior degrees in the other factors and apply the Koszul argument of Theorem~\ref{pellformula}. If a deleted block fails to be positive definite, all section spaces in the slice vanish. This gives $\reg M_n\leq U_n+O(n^2)$, and the identification of the symbolic power with the shifted section module proves the formula. For $d=3$, substituting $n^2\equiv0,1,4,7\pmod9$ gives the four limits in Theorem~\ref{intro:coefficients}(1). For prime $d\equiv1\pmod4$, a square root of $-1$ modulo $d$ lifts modulo $d^2$, so $\delta=1$ occurs, while $d\mid n$ gives $\delta=d^2$. These are the extreme possible values.
\end{proof}

\subsection{The quartic coefficients in the polynomial presentation}\label{masking}
\begin{lemma}\label{persistence}
Use the plane-cubic construction of Lemma~\ref{grouped-lift}, with $r\ge2$. Suppose $M_k$ has a nonzero residual generator in multidegree $\mathbf s$ satisfying the vanishing of every predecessor section space and $1\leq s_i\leq m_i$ for some $i$. For every $n\geq k$ and every $a\ne i$, there is a minimal generator of $P^{(n)}$ in multidegree
$k\mathbf m+\mathbf s+3(n-k)\mathbf e_a$.
\end{lemma}
\begin{proof}
Put $j=n-k$ and lift the section to $G\in P^{(k)}$. The image of $F_a^jG$ in the $\mathbf u=j\mathbf e_a$ summand of \eqref{chain-filtration} is nonzero. Its $i$th coordinate is $km_i+s_i\le(k+1)m_i$. Every earlier quotient has $i$th coordinate at least $(k+1)m_i+1$. Thus a relation expressing $F_a^jG$ by predecessors would descend to this summand. All predecessor section spaces there vanish, a contradiction.
\end{proof}

\begin{proof}[Completion of the proof of Theorem~\ref{intro:coefficients}(1)]
For $d=3$ the generators of Theorem~\ref{quarticosc} have $t=1$. Take $k\le n$ with $k^2\equiv7\bmod9$ and $n-k=O(1)$. Lemma~\ref{persistence} gives the lower bound $n^4/18-O(n^3)$, and \eqref{chain-filtration} the upper bound $n^4/18+O(n^2)$. Thus both invariants of $P^{(n)}$ equal $n^4/18+O(n^3)$, which gives the asserted limit for the inverse image in the polynomial ring.
\end{proof}

More generally, suppose the hypotheses of Lemma~\ref{persistence} hold at orders $k_j\to\infty$ with $k_{j+1}\le Ck_j$ and $|\mathbf s|\ge c k_j^\gamma$ for some $\gamma>0$. For $k_j\le n<k_{j+1}$ the lifted generator has degree at least $c(n/C)^\gamma$.

\subsection{Irrational leading coefficients from a matrix of isogenies}\label{sec:irr-compact}
\begin{theorem}\label{irrationalcoeff}
Fix a prime $p$ and put $\Lambda_p=(p+2+\sqrt{p^2+4p})/2$. For every $c\in\mathbb Q_{>0}$ there is a geometrically prime height-one ideal $\mathfrak p$ in a normal standard graded $\overline{\mathbb F}_p$-domain $R$ for which
\[
 \lim_{n\to\infty}\frac{\reg_R(\mathfrak p^{(n)})}{n^2}
 =\lim_{n\to\infty}\frac{\omega(\mathfrak p^{(n)})}{n^2}=c\Lambda_p .
\]
\end{theorem}
\begin{proof}
Choose $E/\mathbb F_p$ with Frobenius $\pi$ and work over $\overline{\mathbb F}_p$. Give two copies of $E^2$ the product degree-three polarizations. Define the Poincar\'e cross terms of $L$ by $C_0=\left(\begin{smallmatrix}1&\pi\\0&1\end{smallmatrix}\right)$. Pull back both groups by $D=\operatorname{diag}(\pi,1)$. Since $\pi^\dagger\pi=[p]$, we have $D^\dagger D=\operatorname{diag}(p,1)$ and $D^\dagger C_0D=\left(\begin{smallmatrix}p&p\\0&1\end{smallmatrix}\right)$. Rescaling each first coordinate by $1/\sqrt p$ gives
\[
\begin{pmatrix}3sI_2&-nC\\-nC^{\mathrm t}&3tI_2\end{pmatrix},\qquad
 C=\begin{pmatrix}1&\sqrt p\\0&1\end{pmatrix}.
\]
The matrix $C^{\mathrm t}C$ has trace $p+2$ and determinant one. Its largest eigenvalue is $\Lambda_p=(p+2+\sqrt{p^2+4p})/2$.

For $s,t>0$ the Schur complement gives ampleness when $st>\Lambda_p n^2/9$ and excludes sections when $st<\Lambda_p n^2/9$. Equality is impossible because $(p+1)^2<p^2+4p<(p+2)^2$. The two-coordinate bound of Section~\ref{sec:surface-case} with $e_1=e_2=9$ gives $F(M_n)=\Lambda_p n^2/9+O(1)$ for $F=\omega,\reg$. Equation~\eqref{eq:section-module} adds a linear shift, giving Theorem~\ref{intro:coefficients}(2) for $c=1/9$. Replacing $C_0$ by $3aC_0$ and the polarization degrees by $3ab,3$ gives coefficient $(a/b)\Lambda_p$. These coefficients are dense in the positive reals.

\end{proof}

\section{A pencil of quadrics in positive characteristic}\label{sec:pencil}\label{nonreduced}\label{sec:quartic-hyp}\label{sec:frob}
\subsection{Two branches and their common kernel}
Both examples in Theorem~\ref{thm:osc} lead to the same kernel of binary forms. At Frobenius orders we group the monomials by their exponents to obtain the upper bound. To obtain the lower bound we evaluate a kernel generator at the two roots of the quadratic and follow its parameter degree through the recursion in Proposition~\ref{sup-recursion}.

Put $B=k[a,b]$, $C=B[x,y]$, $S=C[z]$, $Q=(x^3,y^3)$ and $I=QS\cap(f,z)$, where $f=axy-b(x^2+y^2)$.
On the quartic, put $T=C[t]$, $R=B[x^3,y^3,tx,ty]$ and $\mathfrak p=(f)T\cap R$. We call the degree in $x,y$ the binary degree and the degree in $a,b$ the parameter degree.
Write $X=x^3$, $Y=y^3$, $U=tx$ and $V=ty$. The irreducible relation $XV^3-YU^3$ presents $R$ as a quartic hypersurface by dimension. On $YV\ne0$ its ring is $B[Y^{\pm1},V^{\pm1},r]$, where $r=U/V=x/y$ and $X/Y=r^3$. Adjoining $y$ with $y^3=Y$ gives the corresponding chart in $B[x,y,t]$ by faithful flatness. The prime is generated there by $f/y^2=ar-b(r^2+1)$. Since $xy$ and $x^2+y^2$ are coprime, $f$ is absolutely irreducible. Since $f$ is coprime to both $y$ and $t$, contraction gives $\mathfrak p^{(n)}=f^nT\cap R$. This chart gives height one over every field extension. The Gorenstein ring $R$ is nonnormal: $x^2y=Yr^2$ has cube $X^2Y$ and is absent in $t$-degree zero.

Let $V_j=k[x,y]_j$ be the space of binary forms of degree $j$, with $V_j=0$ for $j<0$. For $i=0,1,2$, let $\pi_i$ retain the monomials whose $x$-exponent is congruent to $i$ modulo three. The minimal generators in both rings are detected by the graded $B$-module
\begin{equation}\label{boundary-pair}
 K_n=\ker\bigl(B\otimes V_{n+1}\xrightarrow{\ \pi_2 f^n\ } B\otimes\pi_2 V_{3n+1}\bigr).
\end{equation}
We measure parameter degrees in $K_n$ before shifting the source by $n$. As a second syzygy over $B=k[a,b]$, the module $K_n$ is free.

\begin{lemma}\label{sup-gen}
Assume $\operatorname{char} k\ne3$. Each homogeneous basis element of $K_n$ of parameter degree $c$ gives a minimal generator of $I^{(n)}$ and one of $\mathfrak p^{(n)}$, of respective degrees
$4n+1+c,\qquad 2n+1+c $.
\end{lemma}
\begin{proof}
The complete intersections $Q$ and $(f,z)$ have prime radicals $(x,y)$ and $(f,z)$. Their powers are primary, so $I^{(n)}=Q^n\cap(f,z)^n$. Its $z$-degree zero part is $f^n(Q^n:f^n)$. No nonzero multiplier of binary degree below $n$ can reach $Q^n$. In degree $n$ the product would lie in $B[x^3,y^3]$. For a primitive cube root $\zeta$, invariance under $x\mapsto\zeta x$ forces divisibility by $\prod_{i=0}^2 f(\zeta^ix,y)^n$. The conjugates are nonassociate irreducibles by their $by^2$ and $axy$ coefficients. The product of their $n$th powers has degree $6n>3n$. In degree $3n+1$ exactly the monomials retained by $\pi_2$ survive modulo $Q^n$. Thus $n+1$ is the first possible binary degree in the colon. Minimality there is detected modulo $(a,b)$, so every homogeneous basis element of $K_n$ remains minimal after multiplication by $f^n$ in the strand of $z$-degree zero.

In the quartic ring, let $m$ count cubic factors and $l$ count $t$-factors. In binary degree $3m+l$ the allowed $x$-exponents are $\bigcup_{i=0}^m[3i,3i+l]\cap\mathbb Z$. For $l=0$ conjugation gives $m\ge2n$. For $l=1$, remove $t$ and set $y=1$. The allowed forms are $H(x^3)+xJ(x^3)$ with $\deg H,\deg J\le m$.

For the two-branch test, specialize to $a=-1$, $b=y=1$. The roots of $f$ are the two distinct primitive cube roots of unity, and the map $v=x^3$ is \'etale there. For $0\le i<j\le2$, the form $x^iH(v)+x^jJ(v)$ vanishes to order $n$ at both roots precisely when $(v-1)^n$ divides both coefficients. Indeed the two branch values of $(x^i,x^j)$ form an invertible matrix over $k[[v-1]]$, since the ratio of the roots has order three. For $m<n$ this forces $H=J=0$. Remainders modulo $f^n$ on $b\ne0$ give a matrix of full column rank at the specialization, hence also generically. At $(n,1)$ the entire divisibility condition is precisely \eqref{boundary-pair}. Smaller bidegrees cannot contribute and a basis element survives reduction modulo $(a,b)$. The total degree is $m+l+n+c=2n+1+c$.
\end{proof}

\subsection{The linear bound at Frobenius orders}\label{sec:linear-frob}
Fix $n\ge1$ and put $E=k[x,y]/(x^3,y^3)^n$. In binary degree $j$, multiplication by $f^\nu$ gives
\begin{equation}\label{map}
 \Phi_{n,\nu,j}:E_{j-2\nu}\otimes B(-\nu)\longrightarrow E_j\otimes B
 \qquad(1\le\nu\le n).
\end{equation}
Write $\Phi_{n,\nu}=\Phi_{n,\nu,3n+1}$ and $\mathcal K_{n,\nu}=\ker\widetilde\Phi_{n,\nu}$ on $\PP^1_{[a:b]}$. The source in binary degree $n+1$ is untruncated, and the target in degree $3n+1$ retains precisely the residue-two monomials. Hence $\mathcal K_{n,n}=\widetilde K_n(-n)$.

On the parameter line put $A_k=V_{3n+1-2k}\otimes\OO(-k)$ for $1\le k\le n$. Let $b_k$ be the largest shift of $\ker\Phi_{n,k}$, with $b_k=-\infty$ for zero kernel. These kernels are free over $B$, so the shifts can be read from the splitting of $\mathcal K_{n,k}$. For $1\le k\le l\le n$, multiplication by $f^{l-k}$ embeds $A_l$ into $A_k$ on every fiber. Write $A_k/A_l=D(-k)$. The bundle $D$ is globally generated. If $D(-e)$ is globally generated and a nonzero form of degree $d_l$ kills $\coker\widetilde\Phi_{n,l}$, then
\begin{equation}\label{eq:kernel-bound}
                       b_k\le\max\{b_l,k+d_l-e\}.
\end{equation}
Indeed $D'=\mathcal K_{n,k}/\mathcal K_{n,l}$ is the kernel of the induced map from $D(-k)$ to this cokernel. Multiplication by the annihilator embeds $D(-k-d_l)$ in $D'$ with torsion quotient. Hence $H^1(D'(t))=0$ for $t\ge k+d_l-e-1$. The kernel sequence gives $H^1(\mathcal K_{n,k}(t))=0$ as soon as also $t\ge b_l-1$, proving \eqref{eq:kernel-bound}.

\begin{proposition}\label{prop:low}
For $q=p^e\ge2$ with $p\ne3$ one has $\reg_R\mathfrak p^{(q)}=O(q)$ and
\[
 5q+1\le\omega(I^{(q)})\le\reg_S I^{(q)}\le6q+1 .
\]
\end{proposition}
\begin{proof}[Proof of the bounds for $p\ne3$]
First consider the quartic. We prove $\reg_R\mathfrak p^{(mq)}=O_m(q)$ for fixed $m\ge1$. On $T$ the weights $w=(1,1,1/3,1/3,2/3)$ induce the given grading on $R$. Since $k$ is perfect, the monomials $z^\delta$, $z=(a,b,x,y,t)$, $0\le\delta_i<q$, form a basis over $T^q$. In residue class $\delta$, $z^\delta G^q$ belongs to $R\cap f^{mq}T$ exactly when $f^m\mid G$ and every shifted exponent belongs to the semigroup of $R$.

Only finitely many support conditions occur. For an $x,y,t$-exponent $(i,j,l)$ of $G$, set $(I,J,L)=q(i,j,l)+(\delta_x,\delta_y,\delta_t)$. The condition $I+J-L\in3\mathbb N$ imposes a congruence modulo three and the bound $i+j-l\ge\lceil(\delta_t-\delta_x-\delta_y)/q\rceil\in\{-1,0,1\}$. The additional tests $I\equiv0\pmod3$ for $L=0$ and $I\not\equiv2\pmod3$ for $L=1$ concern only $l=0$, since $q\ge2$. As $3\nmid q$, they too depend only on residues.

For each support condition the allowed $G$ divisible by $f^m$ form an $R$-module $N$. At any occurrence its shifted Frobenius image is a direct summand of $R\cap f^{mq}T$, finite over $R^q$. Computing local cohomology on the $q$th powers of the six coordinate generators splits the \v Cech complex into these same summands. Their cohomological ends are $q\operatorname{end}H^i_{R_+}(N)+w\cdot\delta$, with $w\cdot\delta=O(q)$. Finiteness of the list of $N$ gives the bound.

For the polynomial ideal, $\coker\Phi_{q,\nu,j}$ is the binary strand of $B[x,y]/(Q^q,f^\nu)$. Below $3q$ multiplication is injective, and above $3q+1$ the target vanishes. At $3q$, a kernel vector satisfies $f^\nu G\in B[x^3,y^3]$. Conjugation forces $G=(f(\zeta x,y)f(\zeta^2x,y))^\nu H(x^3,y^3)$ with $\deg H=q-2\nu$. This gives either zero kernel or basis vectors of parameter degree $2\nu$ before twisting.

For $j=3q+1$, group the columns of $\Phi_{q,q}$ by $x$-exponent modulo $q$. The target exponents $2,5,\ldots,3q-1$ represent all classes. The source exponents $0,\ldots,q+1$ give two blocks of two columns and singleton blocks elsewhere. Multiplication by $f^q$ shifts exponents by $0,q,2q$. The two-column rows have entries $a^q,b^q$ up to signs and order; each singleton has a nonzero entry among these. Hence
\[
 \mathcal K_{q,q}=\OO(-2q)^{\oplus2},
 \qquad (ab)^q\coker\widetilde\Phi_{q,q}=0 .
\]

Apply \eqref{eq:kernel-bound} with $l=n=q$, $e=0$ and $b_q=d_q=2q$. Every top-strand kernel shift is at most $\nu+2q$. At $j=3q$ the nonzero shifts are $3\nu\le\nu+2q$. The presentation \eqref{map} therefore gives $\reg_B\operatorname{coker}\Phi_{q,\nu,j}\le\nu+2q-2$ in every nonzero strand.
In $z$-degree $q-\nu$ the quotient by $Q^q+(f,z)^q$ has coefficient quotient $B[x,y]/(Q^q,f^\nu)$, and these are all its nonzero $z$-strands. Since $x,y,z$ act nilpotently, local cohomology is computed on $a,b$. Adding the binary and $z$-degrees bounds regularity by $(3q+1)+(q-\nu)+(\nu+2q-2)=6q-1$. The intersection sequence
\[
 0\to S/I^{(q)}\to S/Q^q\oplus S/(f,z)^q
        \to S/(Q^q+(f,z)^q)\to0
\]
therefore gives $\reg_S(S/I^{(q)})\le6q$: the two middle quotients have regularity at most $3q+1$ by the resolutions of powers of complete intersections. Passing to the ideal gives $\reg_S I^{(q)}\le6q+1$. Finally, each two-column block of $\Phi_{q,q}$ has a basis relation of parameter degree $q$ before the source shift. Lemma~\ref{sup-gen} gives $\omega(I^{(q)})\ge5q+1$ and $\omega(\mathfrak p^{(q)})\ge3q+1$.
\end{proof}

\begin{proof}[Proof of Theorem~\ref{intro:pencil}(1)]
Set $n=q$ in \eqref{eq:kernel-bound}. We first prove
\begin{equation}\label{eq:sharper-shift}
                         b_k\le k+7q/4.
\end{equation}
Take $l=c=q/2$ for $q\ge2$. Group exponents modulo $c$. Each target row sees a consecutive part of $(b^c,a^c,b^c)$, and rows in the same class are three steps apart. The source exponents run from $0$ to $3q+1-2c$ and the target exponents are $2,5,\ldots,3q-1$. Thus every row is nonempty, a singleton has entry $b^c$, and every longer row contains both $a^c$ and $b^c$. Since the row supports are disjoint, the relations come from unused columns, repeated entries and the relation between $a^c$ and $b^c$. Hence $b_c\le2c$ and $b^c$ kills the sheaf cokernel. Taking $e=0$ gives $b_k\le q$ for $k\le q/2$.

For $q\ge4$ put $s=q/4$ and take $l=3s$. In each residue class modulo $s$ the target has four rows with quotient exponents $v,v+3,v+6,v+9$, $0\le v\le2$. The source exponents run from $0$ to $6s+1$. The block is the $s$th Frobenius pullback of the matrix $M_{ij}=c_{v+3i-j}$, $0\le i<4$, $0\le j<N$, where
\[
 (c_0,\ldots,c_6)=(b^3,ab^2,a^2b+b^3,a^3,a^2b+b^3,ab^2,b^3)
\]
and all other coefficients vanish. These are the coefficients of $f^3$ in characteristic two. Here $N=6,7$, or $N=8$ when $s=1$. The table includes every $v$ for $N=6,7$. Write $h_d$ for the nullity on coefficient vectors of homogeneous degree $d$, before the source twist.
\[
\begin{array}{cc|c|rr}
 N&v&\gcd(4\text{-rowed minors})&h_4&h_5\\ \hline
 6&0,2&b^5&3&5\\
 6&1&b^4&2&4\\
 7&0&b^4&7&10\\
 7&1,2&b^3&6&9\\
 8&2&b^2&10&14
\end{array}
\]
To compute the table, set $b=1$, $a=T$, and take the four-column determinants in $\mathbb F_2[T]$. Their gcd is $1$ in each row of the table and their maximum degrees are $7,8,8,9,10$, respectively. Homogenizing to degree $12$ gives the middle column. To obtain $h_d$, subtract from $N(d+1)$ the rank over $\mathbb F_2$ of the matrix with entries $[T^{w-m}]c_{v+3i-j}(T,1)$ in row $(i,w)$ and column $(j,m)$, where $0\le w\le d+3$ and $0\le m\le d$.

The maximal minors annihilate the cokernel. On the parameter line their ideal sheaf is generated locally by their gcd, so $b^5$ kills every block cokernel. The free kernel has rank $N-4$. The difference $h_5-h_4=N-4$ counts the basis elements of degree at most five, so it counts them all. Frobenius is flat over $B$. Restoring the twist $3s$ gives $b_{3s}\le8s$ and annihilator $b^{5s}$. With $e=0$ we obtain $b_k\le\max\{8s,k+5s\}\le k+7s$ for $2s<k\le3s$.

It remains to treat $3q/4<k<q$. Use $l=q$ and write $h=q-k$, $m=3q+1-2k$. On $\PP^1_{[x:y]}\times\PP^1_{[a:b]}$, the divisor $\Gamma=(f=0)$ is the graph of the degree-two map $[x:y]\mapsto[x^2+y^2:xy]$. For projection $\pi$ to the parameter line, the divisor sequence gives $D=\pi_*\OO_{h\Gamma}(m,0)$. The kernel before pushforward is $\OO(m-2h,-h)$, with $m-2h=q+1$. The map $h\Gamma\to\PP^1$ is finite. Its filtration by powers of the ideal of $\Gamma$ therefore gives $D$ a filtration with quotients $\pi_*\OO_{\Gamma}(m-4i)$, $0\le i<h$, with degrees on $\Gamma\simeq\PP^1_{[x:y]}$. Indeed $\OO(-\Gamma)|_\Gamma$ has degree $-4$. The smallest of these degrees is $2k-q+5$. Put $e=k-q/2+2$. Twisting each quotient by $-e-1$ on the parameter line subtracts $2(e+1)$ on the graph. The resulting degrees are at least $-1$. Hence $H^1(D(-e-1))=0$, and the splitting theorem on $\PP^1$ makes $D(-e)$ globally generated. Since $b_q=d_q=2q$ are admissible bounds at $q$, we obtain
\[
 b_k\le\max\{2q,5q/2-2\}\le k+7q/4.
\]
At $k=q\ge2$ use $b_q=2q$ directly. The argument for $q=2$ uses only $k=q/2,q$. At $q=k=1$ the top row is $(b,a,b)$, with shifted kernel degrees $1,2$. This proves \eqref{eq:sharper-shift} in all cases.

In binary degree $3q$, a nonzero kernel has shift $3k$ and requires $2k\le q$, as above. Below $3q$ the map is injective. Thus in every strand the quotient has $B$-regularity at most $\max\{0,k-1,k+7q/4-2\}=k+7q/4-2$. Adding the largest binary degree $3q+1$ and passing from quotient to ideal gives $\reg(Q^q+(f^k))\le19q/4+k$. In the intersection sequence the extra $z$-degree is $q-k$. This gives $\reg_S I^{(q)}\le23q/4+1$.
\end{proof}

\subsection{The valuation recursion}
We now follow a single relation through successive Frobenius powers. For $m\ge1$ define $T_m(G)=\pi_2(f^mG)$ and $A_m(G)=\pi_0(f^mG)$ on $B\otimes V_m$. Thus $T_m$ is $m\times(m+1)$ and $A_m$ is square of size $m+1$. Reversing $x,y$ exchanges the residue-two and residue-one projections.

\begin{lemma}\label{sup-rank}
For $\operatorname{char}k\ne3$, the matrix $T_m$ has generic rank $m$, and $A_m$ is generically invertible. The kernel of $T_m$ over $B$ has a primitive homogeneous generator $G_m\in V_m\otimes B_{d(m)}$.
\end{lemma}
\begin{proof}
At $a=-1,b=1$, the two-branch test in Lemma~\ref{sup-gen} applies to $L(v)+xH(v)$. For $T_m$, $\deg L\le m$ and $\deg H<m$, so $L$ is a scalar multiple of $(v-1)^m$ and $H=0$. For $A_m$ divide by the unit $x$ on both branches. Both coefficient degrees are $<m$, so the kernel is zero. These ranks are maximal. A primitive cofactor vector generates the rank-one kernel over the UFD $B$.
\end{proof}

Use the chart $b=y=1$ and the function field $k(t)$ of the double cover of the parameter line given by $a=t+t^{-1}$. Define
\[
 g_m(t)=G_m(t,1;t+t^{-1},1),\qquad
 \eta_m(t)=\frac{t^m g_m(t^{-1})}{g_m(t)}
\]
when the evaluations are nonzero. Write $\ord=\ord_{t=0}$ on $k(t)$ and put $\ell(m)=\ord\eta_m(t)$. Reversal $\widetilde G_m(x,y)=G_m(y,x)$ evaluates to $t^m g_m(t^{-1})$, and $\eta_m(t^{-1})=\eta_m(t)^{-1}$.

The valuation of this ratio bounds the parameter degree of the next relation.
\begin{proposition}\label{sup-recursion}
Let $p=\operatorname{char}k>0$ with $p\ne3$ and put
\[
 \rho=\begin{cases}p,&p\equiv1\pmod3,\\p^2,&p\equiv2\pmod3,\end{cases}
 \qquad h=(\rho-1)/3.
\]
Suppose $g_m$ is nonzero and $\ell=\ell(m)\ge2$. For $M=\rho m+h$ the evaluation $g_M$ is nonzero and
\begin{equation}\label{sup-ellrec}
 \ell(M)\ge \rho\ell-3h=\rho(\ell-1)+1,
\end{equation}
\begin{equation}\label{sup-drec}
 d(M)\ge \rho d(m)+\rho(\ell-1)+2-h.
\end{equation}
\end{proposition}
\begin{proof}
Factor $f^M=f^{\rho m}f^h$ and put $H=f^hG_M$. Its binary degree is $\rho m+\rho-1$. Group the intermediate source of multiplication by $f^{\rho m}$ by residues of the $x$-exponent modulo $\rho$. Each residue has $m+1$ columns. The target projection is to residue two modulo three; since $\rho\equiv1\pmod3$, the block at residue $r$ is the Frobenius transform of $T_m$, its reversal, or $A_m$, for $r\equiv0,1,2\pmod3$, respectively. Frobenius substitution on the parameter polynomial ring is flat. By Lemma~\ref{sup-rank}, write uniquely
\begin{equation}\label{sup-H}
 H=\sum_{r\in P}u_r x^r y^{\rho-1-r}G_m^\rho+
       \sum_{r\in W}u_r x^r y^{\rho-1-r}\widetilde G_m^\rho,
\end{equation}
where $P=\{0,3,\ldots,3h\}$ and $W=\{1,4,\ldots,3h-2\}$. The nonzero coefficients $u_r\in B$ have degree
\begin{equation}\label{sup-D}
 D=d(M)+h-\rho d(m).
\end{equation}

After setting $a=t+t^{-1}$ and $b=y=1$, write $u$ for the affine coordinate $x/y$. In $k(t)[u]$ the specialized quadratic is $f(u,1)=-(u-t)(u-t^{-1})$. Thus $f^h\mid H$ precisely when the coefficients of $Z^j$ in $H(\xi+Z)$ vanish at each $\xi\in\{t,t^{-1}\}$ and $0\le j<h$. These coefficients are the Hasse derivatives. Since $h<\rho$, the $\rho$th powers in \eqref{sup-H} are constant modulo $Z^{h+1}$ at either root. Multiplying the $j$th coefficient by $\xi^j/g_m(\xi)^\rho$ gives the two rows

\begin{equation}\label{sup-jets}
 \big(\tbinom r j t^r\eta_m(t)^{\rho\epsilon_r}\big)_r,
 \qquad
 \big(\tbinom r j t^{-r}\eta_m(t)^{-\rho\epsilon_r}\big)_r,
 \quad 0\le j<h,
\end{equation}
where $\epsilon_r=0$ on $P$ and $1$ on $W$. It acts on $(u_r(t+t^{-1},1))_r$.

To evaluate the order-$h$ Hasse derivatives, set $w_r=r+\rho\ell\epsilon_r$, the valuation of the non-binomial entry in a positive-branch row. All weights of $P$ are smaller than all weights of $W$. Write $s_P=\sum_{P} w_r$ and $s_W=\sum_W w_r$. In a Laplace expansion separating the two branches, a choice $J$ of columns for the first branch has valuation $2\sum_{r\in J}w_r-\sum_r w_r$ if the two constant binomial determinants are nonzero; otherwise that summand is zero.

Over $\mathbb Q$, the leading coefficients of $\binom{z}{j}$ give $\det(\binom{r_i}{j})_{j,i=0}^b=\prod_{i<k}(r_k-r_i)/\prod_{j=0}^b j!$ by Vandermonde \cite[\S2.1]{Kra99}. For a progression of step three this integer is $3^{b(b+1)/2}$, a unit modulo $p$. Let $D_+$ and $D_-$ be the square determinants obtained by appending the order-$h$ row of the positive or negative branch to \eqref{sup-jets}, respectively. For $D_+$ the unique lowest valuation term chooses all of $P$ for the first branch. Both binomial determinants are of the arithmetic progression type. Hence
\begin{equation}\label{sup-plus}
 D_+\ne0,\qquad \ord D_+=s_P-s_W.
\end{equation}
For $D_-$ the first branch uses $h$ columns. Consider first the choice $P\setminus\{0\}$. Its determinant is a power of three. Up to sign, the complementary columns $0,1,4,\ldots,3h-2$ have determinant
\begin{equation}\label{sup-mix}
 3^{h(h-1)/2}\frac{\prod_{j=0}^{h-1}(3j+1)}{h!}.
\end{equation}
If $\rho=p$, the numerator and denominator of the fraction are units modulo $p$. If $\rho=p^2$, write $p=3s+2$. Then $h=sp+2s+1<p^2$, and the indices with $p\mid 3j+1$ are $j=2s+1+ip$, $0\le i<s$. Each of these $s$ factors is less than $p^2$, so the numerator has $p$-adic valuation $s$. Also $v_p(h!)=\lfloor h/p\rfloor=s$. Hence the integer determinant \eqref{sup-mix} is a unit modulo $p$.

A choice of $h$ columns contained in $P$ omits a single weight $3i$, $0\le i\le h$. Its weight sum is $s_P-3i$, so its valuation, if it survives, is $s_P-s_W-6i$. These valuations are distinct. The calculation in \eqref{sup-mix} shows that the choice $i=0$ survives.

It remains to compare choices meeting $W$ with those contained in $P$. The smallest weight sum meeting $W$ exceeds the largest weight sum contained in $P$ by
\[
 (1+\rho\ell)-3(h-1)-3h=\rho(\ell-2)+6>0 .
\]
Thus the least valuation occurs for exactly one nonzero summand of $D_-$. Since its omitted index satisfies $i\le h$, we obtain

\begin{equation}\label{sup-minus}
 D_-\ne0,\qquad \ord D_-\ge s_P-s_W-6h.
\end{equation}

We compare the order-$h$ Hasse derivatives at the two roots. Since $D_+\ne0$, the jet matrix has rank $2h$. The vector of its signed maximal minors spans the kernel. Appending the order-$h$ row evaluates the normalized derivative of $H=f^hG_M$. At $t$, the order-$h$ derivative of $f^h$ is $(-1)^h(t-t^{-1})^h$, and the row contributes $t^h/g_m(t)^\rho$. At $t^{-1}$ the factors are obtained by replacing $t$ with $t^{-1}$. Both determinants are nonzero, so $G_M$ is nonzero at both roots. Taking the ratio gives $\eta_M(t)=\pm t^{3h}\eta_m(t)^\rho D_-/D_+$. The valuation bounds \eqref{sup-plus} and \eqref{sup-minus} now give \eqref{sup-ellrec}.

To bound the parameter degree, consider the maximal minor of \eqref{sup-jets} omitting $3h$ in $P$. Its unique lowest term uses the remaining $P$ for the positive branch, so its valuation is $s_P-3h-s_W$. For a nonzero maximal minor omitting $r\in W$, its valuation is at least $s_P-s_W+w_r-6h$, by taking the $h$ smallest available weights. We show that at least one such minor is nonzero.

If every minor omitting an index in $W$ vanished, the cofactor relation would give $H=G_m^\rho P_0(u^3)$ with
$P_0(v)=\sum_{i=0}^h u_{3i}(t+t^{-1},1)v^i$. The minor omitting $3h$ is nonzero, so $P_0\ne0$. At each $\xi\in\{t,t^{-1}\}$ the specialized $G_m$ is a unit in $k(t)[u]_{(u-\xi)}$. Hence $f^h\mid H$ forces $P_0(u^3)$ to vanish to order at least $h$ at $u=\xi$. In this local ring $u^3-\xi^3=(u-\xi)(u^2+\xi u+\xi^2)$, and the second factor has value $3\xi^2\ne0$ at $u=\xi$. It follows that
\[
 \ord_{v=\xi^3}\!\bigl(P_0(v)\bigr)
 =\ord_{u=\xi}\!\bigl(P_0(u^3)\bigr)\ge h .
\]
Since $t^3$ and $t^{-3}$ are distinct in $k(t)$, the product $(v-t^3)^h(v-t^{-3})^h$ divides $P_0(v)$. This contradicts $\deg P_0\le h<2h$.

For some $r\in W$ we therefore have
\[
 \ord\frac{u_r(t+t^{-1},1)}{u_{3h}(t+t^{-1},1)}
 \ge w_r-3h\ge \rho(\ell-1)+2.
\]
Since $\ord P(t+t^{-1})=-\deg P$ for $0\ne P\in k[Z]$, the valuation on the left is at most $D$. Now \eqref{sup-D} gives \eqref{sup-drec}.
\end{proof}

\begin{corollary}\label{sup-growth}
Put $m_0=\rho$ and $m_{j+1}=\rho m_j+h$. There is a constant $C_p>0$ such that, for every $j\ge0$,
\[
 \ell(m_j)-1\ge(\rho-1)\rho^j,\qquad
 d(m_j)\ge \rho^j\big((\rho-1)j-C_p\big).
\]
In particular, on $n_j=\rho m_j$,
\[
 \liminf_{j\to\infty}\frac{\min\{\omega(I^{(n_j)}),\omega(\mathfrak p^{(n_j)})\}}{n_j\log_\rho n_j}
 \ge\frac{\rho-1}{\rho+1/3}>0.
\]
\end{corollary}
\begin{proof}
For $G_1=ay+bx$ the two evaluations are $2t+t^{-1}$ and $t^2+2$, respectively; thus $\ell(1)=1$ for odd $p$, and $\ell(1)=3$ for $p=2$. Since $\rho\equiv1\pmod3$, $G_\rho=G_1^\rho$ is a primitive generator and $\ell(\rho)=\rho\ell(1)\ge \rho$. By \eqref{sup-ellrec}, $\ell(m_j)-1\ge(\rho-1)\rho^j$. Substitution in \eqref{sup-drec} gives
\[
 \frac{d(m_{j+1})}{\rho^{j+1}}-\frac{d(m_j)}{\rho^j}
 \ge \rho-1+\frac{2-h}{\rho^{j+1}}.
\]
Summing the geometric error term gives the stated bound with $C_p=1+|2-h|/(\rho-1)$. The recursion for $m_j$ gives $m_j=\rho^j(\rho+1/3)-1/3$. At $n=\rho m_j$, grouping $\Phi_{n,n}$ by residues modulo $\rho$ gives a $\rho$th-power transform of $T_{m_j}$ in the residue-zero block: the rows have quotient exponents $3i+2$ and the columns range from zero to $m_j$. This direct summand contributes a basis element of parameter degree $\rho d(m_j)$. Lemma~\ref{sup-gen} and division by $n_j\log_\rho n_j$ give the claim in both rings.
\end{proof}

Together, Proposition~\ref{prop:low} and Corollary~\ref{sup-growth} prove Theorem~\ref{thm:osc}. Polynomial extension preserves the primary symbolic powers and their regularity, giving Gorenstein hypersurface examples in every dimension at least five.

For example, when $p=m=7$, the five columns of \eqref{sup-H}, reduced modulo $(u^2-au+1)^2$ at $b=y=1$, have primitive cofactor degrees $286,248,289,245,292$ in order $0,1,3,4,6$. Thus $d(51)=339$. Evaluating at $u=t$, $a=t+t^{-1}$ gives extreme exponents $-335,343$ and $\ell(51)=51+335-343=43$.

\subsection{An explicit sequence in characteristic two}\label{sec:explicit-two}
\begin{lemma} In characteristic two, for $j\ge1$, put $m_j=(4^j-1)/3$, $n_j=2m_j$, and $d_j=(j-7/6)4^j+5/3$. Then $d(m_j)=d_j$ and
\[
 G_{m_j}(x,y;x^2+y^2,xy)/
 G_{m_j}(y,x;x^2+y^2,xy)=(y/x)^{3m_j}.
\]
Both evaluations are nonzero.
\end{lemma}
\begin{proof}
For $G_1=ay+bx$ the evaluations are $y^3,x^3$. Assume the ratio formula for $l=m_j$ and put $m=4l+1$. The block decomposition \eqref{sup-H} with $\rho=4$ expresses $H=fG_m$ uniquely as a combination of $y^3G_l^4$, $xy^2\widetilde G_l^4$, and $x^3G_l^4$. Such a combination is divisible by $f$ precisely when it vanishes at both roots. On $b=y=1$, write $a=t+t^{-1}$. The inductive ratio gives $G_l(t,1;a,1)/G_l(t^{-1},1;a,1)=t^{-2l}$. Consequently the two linear equations for the coefficients of the three vectors are
\[
 h_0+h_1t^{12l+1}+h_3t^3=0,\qquad
 h_0+h_1t^{-(12l+1)}+h_3t^{-3}=0.
\]
Set $N=12l+1$ and $D_i(A)=t^i+t^{-i}$ for $A=t+t^{-1}$. The recurrence $D_{i+1}=AD_i+D_{i-1}$, $D_0=0,D_1=A$, shows that each $D_i$ for $i>0$ is monic of degree $i$ and divisible by $A$. The primitive cofactor vector is $(D_{N-3}/A,D_3/A,D_N/A)$: the gcd is one since $D_3/A=A^2+1$ and $D_N(1)=1$ (use a primitive cube root and $N\equiv1\pmod3$). Homogenize to degree $12l$ in $a,b$. There is no further common factor at $b=0$ because the last coordinate has a nonzero $a^{12l}$ term. The resulting combination $H$ of the three intermediate vectors is divisible by $f$ over the fraction field, hence over $B$ by Gauss's lemma. The residue classes modulo four are disjoint, so $H$ is primitive, and $G_m=H/f$ is primitive. Its parameter degree is $4d(l)+12l-1$.

To verify the inductive ratio, differentiate $H=fG_m$ in $x$, keeping the parameters fixed, and restrict to $(a,b)=(x^2+y^2,xy)$. Fourth powers have zero derivative, and $f=0$ on this graph. Combining the differentiated identity with $H=0$ there gives
\[
 G_m=\frac{h_0y^2G_l^4}{ax}
\]
in the function field of the graph. It is nonzero, since the parameter map is dominant and the previous evaluation is nonzero. Interchanging $x,y$ proves the ratio. The recurrence $d(4l+1)=4d(l)+12l-1$, $d(1)=1$, solves to the displayed $d_j$.
\end{proof}

At $n=n_j$, separating the even and odd $x$-exponents in the map defining $K_n$ gives the Frobenius transforms of $T_{m_j}$ and its reversal. Both basis elements have parameter degree $2d_j$. By Lemma~\ref{sup-gen} the resulting generator degrees are $2n_j+1+2d_j$ on the quartic and $4n_j+1+2d_j$ in the polynomial ring. Since $2d_j/n_j=3j+O(1)$, the former is $3n_j\log_4 n_j+O(n_j)$.

\subsection{Finite accumulation points of the normalized regularities}\label{sec:finite-slopes}

\begin{lemma}\label{cor:rays}
Fix $m\ge1$. As $q=p^e\equiv1\pmod3$ varies with $e\ge1$, $\reg_S I^{(mq)}/(mq)$ and $\reg_R\mathfrak p^{(mq)}/(mq)$ are bounded. Their respective lower bounds are $4+d(m)/m$ and $2+d(m)/m$.
\end{lemma}
\begin{proof}
Put $n=mq$. Multiplication by $(f^m)^q$ in binary degree $3n+1$ splits by $x$-exponent modulo $q$. Residues zero and one give the Frobenius transforms of $T_m$ and its reversal. Every other block is the transform of $V_{m-1}\to\pi_i V_{3m-1}$, $H\mapsto\pi_i(f^mH)$, for a residue projection $\pi_i$, $i=0,1,2$. At $a=-1,b=1$ the two permitted residues have coefficient polynomials of degree $<m$ in $x^3$. The two-branch test in Lemma~\ref{sup-gen} makes the kernel zero.

Let $\Delta_m$ be the product of the determinants of these three square maps. The first $m$ columns of each rectangular block form one of these square maps. The adjugate identity shows that $\Delta_m^q$ kills the top cokernel. The two generators of the top kernel have parameter degree $qd(m)$ before twisting, so Lemma~\ref{sup-gen} gives both lower bounds with an additional $1/n$.

Apply \eqref{eq:kernel-bound} with $l=n$, $e=0$, $b_n=n+qd(m)$ and $d_n=q\deg\Delta_m$. At binary degree $3n+1$ the shifts are $O_m(q)$ uniformly in $\nu$. At degree $3n$ conjugation bounds the parameter degrees before the source twist by $2n$, and below $3n$ multiplication is injective. The strand and intersection sequences of Proposition~\ref{prop:low} now give $\reg_S I^{(mq)}=O_m(q)$. The same proposition gives the quartic bound.

\end{proof}

For each $m$ the bounded pairs in Lemma~\ref{cor:rays} have an accumulation point. Both coordinates can be arbitrarily large since $d(m)/m$ is unbounded by Corollary~\ref{sup-growth}.

\subsection{The exceptional characteristics}\label{sec:exceptional}
The intersection $I^{(n)}=Q^n\cap(f,z)^n$ commutes with field extension. Thus $r_p(n):=\reg_S I^{(n)}$ depends only on the characteristic. In characteristic zero, H\`a and Trung give $r_0(2m)=m^2+9m+1$ for $m\ge1$ and $r_0(2m+1)=m^2+11m+6$ for $m\ge0$ \cite[Theorem~1.2]{HT}. In particular $r_0(n)/n^2\to1/4$.

\begin{proof}[Proof of Theorem~\ref{intro:pencil}(2)]
Assume $\operatorname{char}k=3$. Put $X=x^3$, $Y=y^3$ and $C_3=B[X,Y]$. Write $\nu=3l+r$ with $0\le r<3$. In $B[x,y]=\bigoplus_{0\le i,j<3}x^iy^j C_3$, each coefficient ideal of $Q^n$ is $(X,Y)^n$. The polynomial $f^3=a^3XY-b^3(X^2+Y^2)$ is homogeneous of degree two in $X,Y$. Since $C_3$ is a domain, multiplication by $(f^3)^l$ raises the least $X,Y$-degree of every nonzero coefficient by exactly $2l$. Thus
\begin{equation}\label{eq:pencil-colon-three}
 (Q^n:f^\nu)=(Q^{n-2l}:f^r)\qquad(1\le\nu\le n).
\end{equation}
For $e=0,1$, the source of \eqref{map} in binary degree $3n+e$ is untruncated. Its kernel before the parameter shift is therefore the degree $3n'+e-2r$ part of the colon on the right, where $n'=n-2l$.

For $r=0$ these kernels have bases with constant coefficients. At $3n'$, a product $f^r G\in B[X,Y]$ for $r=1,2$ has root multiplicities divisible by three over the algebraic closure of $k(a,b)$. The generic quadratic is separable, so $G=f^{3-r}H(X,Y)$ by primitivity and decomposition by residues. The basis degrees are at most two. In binary degree $3n'+1$ with $r=1$, each row $(-b,a,-b)$ has syzygies of parameter degrees zero and one.

For $r=2$, write the source form as $G=x^2yU+xy^2V+W$, where $U,V,W\in B[X,Y]$ have degrees $n'-2,n'-2,n'-1$ in $X,Y$. Only the $x^2y^2$ component of $f^2G$ survives modulo $Q^{n'}$. Its coefficient is the product of the row
\[
 (b^2Y+abX,\ b^2X+abY,\ a^2-b^2)
\]
with $(U,V,W)^{\mathrm t}$. The row has two syzygies $(b,-a,bY)$ and $(-a,b,bX)$. The determinant of their first two coordinates is $b^2-a^2\ne0$. Over $k(a,b)$, their multiples by monomials of degree $n'-2$ in $X,Y$ therefore give every pair $(U,V)$, and the row equation determines $W$. These syzygies have parameter degree one and span the kernel over $k(a,b)$. A graded free summand over $B$ generated in higher degree would receive zero projection from every one of them. Hence all basis degrees are at most one.

After the source shift by $\nu$, these basis degrees bound the cokernel regularities in binary degrees $3n$ and $3n+1$ by $\nu$ and $\nu-1$, respectively. Below $3n$ the map is injective and the cokernel has regularity at most $\nu-1$. Above $3n+1$ the target vanishes. At $3n+1$ the image is nonzero: the term $(-b)^\nu y^{2\nu}$ acting on $x^2y^{3n-1-2\nu}$ survives modulo $Q^n$. Since the entire image is generated in parameter degree $\nu>0$, the cokernel has a minimal first syzygy in that degree. Its regularity is thus at least $\nu-1$. Adding the binary degrees gives quotient regularity exactly $3n+\nu$, or $\reg(Q^n+(f^\nu))=3n+\nu+1$. The $z$-strand calculation now gives $\reg_S I^{(n)}=4n+2$ for $n>1$ by the intersection exact sequence, since the last quotient has regularity $4n>3n+1$. 

For $n=1$, the multiplier $ay^2+bxy$ lies in $(Q:f)$. In binary degree one there is no nonzero multiplier, since $f$ cannot divide a nonzero cubic in $B[x^3,y^3]$ (its root multiplicities are multiples of three). In degree two the constant-parameter kernel is spanned by $x^2-y^2$, whose $xy$ coefficient vanishes. Thus $ay^2+bxy$ is minimal and $f(ay^2+bxy)$ gives degree six in $I$; the preceding upper bound also gives six.
\end{proof}

\begin{corollary}\label{cor:arithmetic}
For this integral pencil,
\[
 \lim_{n\to\infty}\lim_{p\to\infty}\frac{r_p(n)}{n^2}=\frac14,\qquad
 \lim_{p\to\infty}\liminf_{n\to\infty}\frac{r_p(n)}{n^2}=0 .
\]
\end{corollary}
\begin{proof}
Fix $n$. Generic freeness over $\mathbb Z$ makes the intersection sequence for $Q^n,(f,z)^n$ exact after reduction outside finitely many primes. The same argument on the cycles, boundaries and homology of the Koszul complex makes its homology commute with reduction. This homology is finite over the base, since all five variables annihilate it. Thus the graded Betti numbers agree with those over $\mathbb Q$ for $p\gg_n0$. The characteristic-zero formula gives the first limit, and Proposition~\ref{prop:low} and Theorem~\ref{intro:pencil}(2) give the second.
\end{proof}

\begin{proof}[Proof of the finite generation assertion in Theorem~\ref{intro:pencil}]
Since $I^{(n)}=Q^n\cap(f,z)^n$ commutes with field extension, faithful flatness detects generation in bounded symbolic degree. We may thus work over an algebraically closed field. Products of finitely many homogeneous algebra generators give $\omega(I^{(n)})=O(n)$, excluding $p\ne3$ by Theorem~\ref{thm:osc}. For $p=3$, put $C_{v,r}=Q^v:f^r$, $0\le r<3$. Artin--Rees for $f^rB[x,y]\subset B[x,y]$, followed by division by $f^r$, gives $C_{v,r}=QC_{v-1,r}$ for $v\gg0$ uniformly in $r$.

For $i<n$, write $n-i=3l+r$. Equation~\eqref{eq:pencil-colon-three} gives the $z$-degree $i$ part of $I^{(n)}$ as $z^if^{n-i}C_{n-2l,r}$, with $n-2l\ge n/3$. For $n\gg0$ the recursion factors out $f^3Q\subset I^{(3)}$ if $l\ge1$, leaving the $i$th strand of $I^{(n-3)}$. If $l=0$, then $i=n-r\ge1$ and $zQ$ factors out, leaving the $(i-1)$st strand of $I^{(n-1)}$. For $i\ge n$ the strand $z^iQ^n$ admits the same $zQ$ factor. Thus bounded symbolic degrees generate.
\end{proof}

\subsection{Normalization of the quartic}
Adjoining $x^2y,xy^2$ normalizes the quartic of Theorem~\ref{thm:osc}: these integral monomials lie in its fraction field and complete its semigroup to all $i,j,l\ge0$ with $i+j-l\in3\mathbb N$. Write $R'$ for this normal semigroup ring and $\mathfrak p'=fB[x,y,t]\cap R'$. On the chart of Lemma~\ref{sup-gen}, the $(m,l)$-piece of $(\mathfrak p')^{(n)}$ is $t^lf^nB[x,y]_{3m+l-2n}$ in binary degree. Removing $t^lf^n$ identifies its symbolic Rees algebra with the semigroup algebra over $B$ of $\{(i,j,m,l,n)\in\mathbb N^5:i+j+2n=3m+l\}$. It is normal and finitely generated by Gordan's lemma. Multiplication by $(tx)^2$ sends it into the original symbolic algebra, since every exponent in $t$-degree at least two is allowed. This common conductor gives the same fraction field and makes every element of the larger algebra almost integral. Being Noetherian and normal, it is therefore the complete integral closure. Its finite generation gives a finite limiting regularity slope on $R'$ \cite{HNN}.

\subsection{Tangent cones of the pencil}\label{sec:branch-tangent}
The intersection $Q^n\cap(f,z)^n$ also occurs in a tangent cone. The construction works for any two nonzero proper homogeneous ideals $Q,J$ of a standard polynomial ring $C$ over $k$. Put $D=C[u]$ and set
\[
 A=\big(D[t]/(t(t-u^2))\big)_{(C_+,u,t)},\qquad
 \m=(C_+,u,t)A,\qquad M=tQA+(t-u^2)JA .
\]
The two branches $t=0$ and $t=u^2$ have the same tangent hyperplane. Their equations annihilate one another in $A$ and have the same initial form in $\operatorname{gr}_{\m}A$.

\begin{proposition}\label{prop:branch-tangent}
Write $E_n=Q^n\cap J^n$ and $H_n=Q^n+J^n$. For every $n\ge1$ there is an isomorphism of graded $D$-modules
\[
 \operatorname{gr}_{\m}(A/M^n)\simeq
 D/(u^{2n}E_nD)\ \oplus\ \big(D/(u^{2n-2}H_nD)\big)(-1).
\]
In particular,
\[
 \reg\operatorname{gr}_{\m}(A/M^n)
 =\max\{2n-1+\reg E_n,\ 2n-2+\reg H_n\}.
\]
\end{proposition}
\begin{proof}
The hypersurface before localization is $D\oplus tD$. Since $t^2=u^2t$, $(t-u^2)^2=-u^2(t-u^2)$ and $t(t-u^2)=0$, the $n$th power of the branch ideal $tQ+(t-u^2)J$ consists of the elements
\[
 u^{2n-2}\big(t(a+b)-u^2 b\big),\qquad a\in Q^nD,\ b\in J^nD .
\]
The tangent cone of $A$ is $D[t]/(t^2)$: reducing $t^2$ raises total degree in the normal form $c+td$, and local denominators have nonzero constant term.

Suppress $u^{2n-2}$. Writing homogeneous $h\in H_nD$ as $a+b$ in its degree gives lowest form $th$ for $h\ne0$. Taking $a=-b$ gives all of $u^2 E_nD$. Conversely, suppose $t(a+b)-u^2b$ has order $l$. Its degree-$l$ part has $t$-coefficient $(a+b)_{l-1}\in H_nD$. The preceding degree vanishes, so $a_{l-2}=-b_{l-2}$ and the scalar part $-u^2b_{l-2}$ lies in $u^2E_nD$. Subscripts below zero denote zero. Restoring the factor proves the decomposition. As $t^2=0$ in the tangent cone, local cohomology is computed on the variables of $D$. Now $\reg D/(u^dUD)=d+\reg_C U-1$ for $d\ge0$ and $0\ne U\subsetneq C$ homogeneous, giving the formula.
\end{proof}

The exact sequence of the sum and intersection gives $\reg H_n\le\max\{\reg Q^n,\reg J^n,\reg E_n-1\}$. By eventual linearity for ordinary powers \cite{CHT,Kod}, every linear bound for $\reg E_n$ along a subsequence passes to the tangent cones. For the pencil the intersection determines their regularity at every order.

\begin{proof}[Proof of Corollary~\ref{intro:tangent}]
Apply Proposition~\ref{prop:branch-tangent} with $C=k[a,b,x,y,z]$, $Q=(x^3,y^3)$ and $J=(f,z)$. Then $E_n=I^{(n)}$ since $Q^n$ and $J^n$ are primary. The image of $E_n$ modulo $(a,b)$ is $z^nQ^n$: it contains this product and lies in $(z^n)\cap Q^n=z^nQ^n$ in $k[x,y,z]$. The image starts in degree $4n$, so $\reg E_n\ge\omega(E_n)\ge4n$. For a regular sequence of degrees $d\le e$, the adjacent relations among the product generators of its $n$th power have maximal degree $ne+d$. Its two-term resolution therefore gives $\reg Q^n=3n+2$ and $\reg J^n=3n$ in our case. Both are at most $\reg E_n+1$, so the intersection attains the maximum in Proposition~\ref{prop:branch-tangent}. The bounds follow from Theorem~\ref{thm:osc}.
\end{proof}

\section{Finite generation for nullcones and varieties of complexes}\label{sec:split}
We now give a sufficient condition for normalized regularity to converge. Let $P$ be a nonzero homogeneous prime in a polynomial ring $S$. Its symbolic Rees algebra and symbolic associated graded algebra are
\[
 \mathcal R_s(P)=\bigoplus_{n\ge0}P^{(n)}T^n,\qquad
 G_s(P)=\bigoplus_{n\ge0}P^{(n)}/P^{(n+1)},\qquad P^{(0)}=S .
\]
Finite generation of $\mathcal R_s(P)$ implies convergence by \cite[Theorem~3.4]{HNN}. To prove finite generation, we first compare symbolic orders $pn+1$ and $n+1$ at the generic point of $P$.

\subsection{A criterion at one Frobenius order}
Let $(A,\mathfrak m)$ be an $F$-finite regular local ring of characteristic $p>0$. Write $F_*A$ for $A$ with its scalar action through Frobenius. A radical ideal $P$ is \emph{symbolic $F$-split} if a retraction $\phi:F_*A\to A$ of Frobenius satisfies
$\phi(F_*P^{(pj+1)})\subseteq P^{(j+1)}\qquad(j\ge0)$.
This is the filtration splitting of \cite{DMN}. For a nonzero proper unmixed radical ideal $P$ of height $h$, put
\[
 \nu(q)=\max\{s:P^{(s)}\not\subseteq\mathfrak m^{[q]}\},
 \qquad c=\lim_{e\to\infty}\nu(p^e)/p^e ,
\]
with $P^{(0)}=A$. Koley and Kumar proved that $c=h$ implies symbolic $F$-splitting \cite{KK26}.

\begin{lemma}\label{col:local}
Let $P$ be a nonzero proper unmixed radical ideal of height $h$ in a regular local ring of characteristic $p>0$. For every $j\ge h-1$,
\[
 \big((P^{(j+1)})^{[q]}:P^{(qj+1)}\big)=P^{(h(q-1))}.
\]
The right side is contained in the left for all $j\ge0$.
\end{lemma}
\begin{proof}
Frobenius is flat by Kunz's theorem \cite{Kun69}. It preserves intersections and the primary components defining $(P^{(j+1)})^{[q]}$. Indeed, on a primary quotient each element outside its radical remains a nonzerodivisor after flat base change, first for its $q$th power and hence for the element itself. It suffices to localize at each minimal prime of $P$ and then contract. After completion there, we are in a power series ring with maximal ideal $(x_1,\ldots,x_h)$. A monomial $x^\gamma$ belongs to the Frobenius power of its $(j+1)$st power precisely when $\sum_i\lfloor\gamma_i/q\rfloor\ge j+1$. If $|\alpha|\ge h(q-1)$ and $|\beta|\ge qj+1$, this holds for $\gamma=\alpha+\beta$. If $|\alpha|<h(q-1)$, choose $t_i\ge\lfloor\alpha_i/q\rfloor$ with $\sum t_i=j$; this is possible for $j\ge h-1$. Then $\beta_i=qt_i+q-1-\alpha_i$ are nonnegative, $|\beta|\ge qj+1$, and the sum of quotient digits is $j$. This computes the monomial colon in both directions.
\end{proof}

\begin{theorem}\label{split:test}
Let $(A,\mathfrak m)$ be an $F$-finite regular local ring of characteristic $p>0$, and let $P$ be a nonzero proper unmixed radical ideal of height $h$. The following conditions are equivalent.
\[
 \begin{alignedat}{2}
 &\textnormal{(i)}\quad P\text{ is symbolic }F\text{-split};\qquad
 & &\textnormal{(ii)}\quad P^{(h(p-1))}\not\subseteq\mathfrak m^{[p]};\\
 &\textnormal{(iii)}\quad \nu(q)=h(q-1)\text{ for every }q=p^e,\ e\ge1;\qquad
 & &\textnormal{(iv)}\quad c=h.
 \end{alignedat}
\]
If they fail, $c\le h-1/p$.
\end{theorem}
The implication \textup{(i)}$\Rightarrow$\textup{(iv)} gives Theorem~\ref{intro:threshold}.
\begin{proof}
Fix a generator $\tau$ of $\operatorname{Hom}_A(F_*A,A)$ over $F_*A$. The map $F_*x\mapsto\tau(F_*(ux))$ sends $F_*J$ into $K$ precisely when $u\in(K^{[p]}:J)$. By Lemma~\ref{col:local}, the compatible multipliers form $C=P^{(h(p-1))}$, already determined by $j=h-1$. If $C\subseteq\mathfrak m^{[p]}$, every compatible map sends $F_*1$ into $\mathfrak m$. Otherwise choose $u\in C\setminus\mathfrak m^{[p]}$. Then $F_*u$ has a unit coordinate in the free module $F_*A$, so some functional $\lambda=\tau(F_*(v\,\cdot))$ sends $F_*u$ to $1$. The multiplier $vu\in C$ gives a compatible retraction, proving (i)$\Leftrightarrow$(ii).

For $q=p^e$, let $\phi_q$ be the iterated retraction. Choose a generator $\tau_q$ of $\operatorname{Hom}_A(F_*^eA,A)$ over $F_*^eA$ and write $\phi_q(F_*^e x)=\tau_q(F_*^e(u_qx))$. Since $\phi_q(F_*^e P^{(qj+1)})\subseteq P^{(j+1)}$, Lemma~\ref{col:local} at $j=h-1$ gives $u_q\in P^{(h(q-1))}$. Also $\tau_q(F_*^e u_q)=\phi_q(F_*^e1)=1$. By $A$-linearity, $\tau_q(F_*^e\mathfrak m^{[q]})\subseteq\mathfrak m$, so $u_q\notin\mathfrak m^{[q]}$. Thus $\nu(q)\ge h(q-1)$. At the minimal primes the monomial count in Lemma~\ref{col:local} gives
\[
 P^{(q(s-1)+h(q-1)+1)}\subseteq(P^{(s)})^{[q]}\qquad(s\ge1).
\]
Taking $s=1$ gives $\nu(q)\le h(q-1)$, proving (i)$\Rightarrow$(iii)$\Rightarrow$(iv). With $s=\nu(q_0)+1$, the same containment and flatness of Frobenius give $\nu(qq_0)\le q\nu(q_0)+h(q-1)$. Raising a surviving element to its $q$th power gives $\nu(qq_0)\ge q\nu(q_0)$. Hence $\nu(p^e)/p^e$ increases to $c$, and $c\le(\nu(p)+h)/p$. If (ii) fails, $\nu(p)\le h(p-1)-1$ and $c\le h-1/p$.

\end{proof}

\subsection{Squarefree initial terms and symbolic powers}\label{sec:squarefree}
For a decreasing multiplicative filtration $(J_n)$ of homogeneous ideals in a positively graded polynomial ring, the associated graded algebra is a quotient of the Rees algebra. The converse implication for finite generation holds if $(J_s)_d=0$ for $s\gg0$ in each degree $d$. Lift homogeneous generators of the associated graded algebra of orders at most $b$. Successive subtraction in degree $d$ expresses each element of $(J_n)_d$ as a sum of products of lifts of total order at least $n$. Lowering their orders to total order $n$ gives generation in orders at most $b$. For symbolic powers, separation follows from Krull intersection at the prime.

Squarefree leading monomials detect symbolic $F$-splitting \cite{DMN}. Under Noetherianity of the initial algebra and in sufficiently large characteristic over a perfect field, \cite[Proposition~2.4 in the preprint]{DMNSV} relates the squarefree condition at height $h$ to equality of the initial and symbolic filtrations. To deduce finite generation, we determine the symbolic order of each monomial in the initial filtration. The next lemma reduces this step to a statement about vertex covers.

\begin{lemma}\label{lem:monomial-order}
Let $J\subset k[x_1,\ldots,x_d]$ be a nonzero proper squarefree monomial ideal. Put
$u(\alpha)=\min_A\sum_{i\in A}\alpha_i$, where $(x_i:i\in A)$ runs over its minimal primes. Suppose $v:\mathbb N^d\to\mathbb N$ is nondecreasing in each coordinate, superadditive, and satisfies $v(p\alpha)=pv(\alpha)$ for some integer $p>1$. If $v\le u$ and $v(\gamma)\ge1$ for every minimal generator $x^\gamma$ of $J$, then $v=u$.
\end{lemma}
\begin{proof}
Write $p^e=kq_e+r_e$, $0\le r_e<k$. Superadditivity gives $p^e v(\alpha)\ge q_e v(k\alpha)$. Letting $e$ increase and applying the reverse inequality from superadditivity gives $v(k\alpha)=kv(\alpha)$. Thus $v$ extends by homogeneity to a concave function on the rational positive orthant. On each compact box in the interior its coordinate secant slopes are bounded by the bounds $0\le v\le\sum x_i$ on a slightly larger box. It therefore extends to a locally Lipschitz concave function in the interior.

At a differentiability point $z$, both $a_N/N$ and $(a_N+e_i)/N$, with $a_N=\lfloor Nz\rfloor$, lie within $O(1/N)$ of $z$. Subtract their first-order expansions and use homogeneity. The nonnegative integers $v(a_N+e_i)-v(a_N)$ converge to $\partial_i v(z)$, so $g=\nabla v(z)\in\mathbb N^d$. For each generator $x^\gamma$, superadditivity and $v(\gamma)\ge1$ give $v(z+t\gamma)\ge v(z)+t$, hence $g\cdot\gamma\ge1$. The support of $g$ thus contains a minimal vertex cover $A$, and Euler's identity gives $v(z)=g\cdot z\ge\sum_{i\in A}z_i\ge u(z)$. The differentiability points are dense by \cite[Theorem~25.5]{Roc70} applied to $-v$. Continuity gives equality throughout the interior.

For a boundary point $z$, let $I=\{i:z_i>0\}$. On this face only generator supports contained in $I$ need to be covered. Indeed, a cover of all supports restricts to a cover of these supports with the same weight. Conversely, adjoining $I^c$ extends any such cover to a cover of all supports at no extra cost. If there are no supports contained in $I$, then $0\le v(z)\le u(z)=0$. Otherwise the restriction of $v$ to the face satisfies the same hypotheses for the restricted family. The interior argument in $\mathbb R^I$ now gives $v(z)=u(z)$.
\end{proof}

\begin{proof}[Proof of Theorem~\ref{intro:squarefree}]
Choose $f\in P^{(h)}$ with squarefree leading monomial $x^\beta$. Put $K_n=\inw_\prec(P^{(n)})$ and $J=K_1$. Lemma~\ref{col:local}, applied at $P$ and contracted, gives $f^{p-1}P^{(pn+1)}\subseteq(P^{(n+1)})^{[p]}$. Taking initial ideals yields
\[
 x^{(p-1)\beta}K_{pn+1}\subseteq K_{n+1}^{[p]} .
\]
Indeed Buchberger's criterion shows that the $p$th powers of a Gr\"obner basis form a Gr\"obner basis of the Frobenius power. Since $\beta_i\in\{0,1\}$, one has $\lfloor(p\alpha_i+(p-1)\beta_i)/p\rfloor=\alpha_i$ for every $i$. Thus membership of $x^{p\alpha+(p-1)\beta}$ in $K_{n+1}^{[p]}$ forces $x^\alpha\in K_{n+1}$. With $n=0$ this proves that $J$ is radical, by iterating the implication $x^{p\alpha}\in J\Rightarrow x^\alpha\in J$.

We have $J^n\subset K_n\subset J^{(n)}$. The second inclusion is the symbolic-power containment of Sullivant \cite[Proposition~5.1]{Sul}. Over the given field, let $x^\alpha$ be a leading term of a form in $P^{(n)}$ and let $Q_A=(x_i:i\in A)$ be a minimal prime of $J$. If $\sum_{i\in A}\alpha_i<n$, apply the Hasse derivative with multi-index $\alpha$ on $A$ and zero elsewhere. By the product rule after localization at $P$, this derivative sends $P^{(n)}$ into $P$. On the leading monomial its coefficient is one. Every other surviving term remains smaller after division by the same monomial. The derivative therefore has leading monomial outside $Q_A$, contradicting $J\subset Q_A$.

For $v(\alpha)=\max\{n:x^\alpha\in K_n\}$ these inclusions give $0\le v\le u$. Since each $K_n$ is a monomial ideal, $v$ is nondecreasing in each coordinate. The inclusions $K_mK_n\subseteq K_{m+n}$ make $v$ superadditive. In particular $v(p\alpha)\ge pv(\alpha)$. Strict inequality would put $x^{p\alpha}$ in $K_{pv(\alpha)+1}$ and hence $x^\alpha$ in $K_{v(\alpha)+1}$ by the Frobenius containment. Thus $v(p\alpha)=pv(\alpha)$. Since $K_1=J$, Lemma~\ref{lem:monomial-order} gives $v=u$, equivalently $K_n=J^{(n)}$ for all $n$.

The lattice points of the rational cone $\sum_{i\in A}\alpha_i\ge n$, $\alpha_i,n\ge0$, define the vertex cover algebra with facets $A$ \cite{HHiT}. Lift its finite Hilbert basis to homogeneous elements of $\mathcal R_s(P)$. Subtracting a product of lifts strictly decreases the leading monomial at fixed degree. Reduction terminates, so the lifts generate $\mathcal R_s(P)$ and their images generate $G_s(P)$.
\end{proof}

\subsection{Symplectic nullcones and varieties of complexes}\label{sec:nullcones}

\begin{lemma}\label{lem:ag-specialize}
Let $P_{\mathbb Z}\subset\mathbb Z[x_1,\ldots,x_d]$ be a homogeneous ideal. Assume that its generic fiber $P_{\mathbb Q}$ and its fibers $P_p$ over all sufficiently large primes are geometrically prime of the same height $h$. Fix a term order $\prec$. If
\[
 \inw_\prec(P_p^{(n)})=(\inw_\prec P_p)^{(n)}
 \quad\text{and}\quad \inw_\prec P_p\text{ is squarefree}
\]
for all $n\ge1$ in those fibers, the same assertions hold over $\mathbb Q$ and its field extensions.
\end{lemma}
\begin{proof}
The regular local ring at $P_{\mathbb Q}$ has dimension $h$, so $h$ elements generate $P_{\mathbb Q}$ on some $D(g)$ meeting its generic point. Clear denominators in the generators and their relations. Outside finitely many characteristics they generate on $D(g)$, and reduction of a Gr\"obner basis preserves $g\notin P_p$. On this open the prime is locally a complete intersection. Its associated graded ring is locally polynomial over the integral quotient, so the successive quotients are torsion free there. Its powers are primary on $D(g)$, giving $P^{(n)}=P^n:g^\infty$ by contraction.

Fix the symbolic order $n$ and eliminate $z$ from $(P^n,1-zg)$ with a block order inducing $\prec$. The two Gr\"obner bases, for elimination and for $P$, retain their leading monomials modulo all but finitely many primes depending on $n$. Comparing with one such fiber gives squarefree $J=\inw_\prec P_{\mathbb Q}$ and $\inw_\prec(P_{\mathbb Q}^{(n)})=J^{(n)}$, since the latter monomial ideal depends only on the minimal covers of $J$. Geometric primality and flatness preserve the saturation formula under field extension, and the same bases still apply.
\end{proof}

\begin{proof}[Proof of Corollary~\ref{intro:nullcones}]
For the symplectic nullcone, the $h$ column pairings in \cite[proof of Corollary~3.7]{PTW25} have product in $P^h$ with squarefree leading term, where $h=\operatorname{ht}P$. For $P=0$ both algebras equal the base ring. For the variety of complexes \cite{DCS} in the corollary, the construction in \cite[Corollary~5.8]{PTW25} treats $r+s=t$. We construct a product for all the stated rank bounds.

Write $I_j(W)$ for the ideal of $j$-rowed minors of a matrix $W$ (zero if there are none). In the coordinates of Corollary~\ref{intro:nullcones}, the defining ideal is $P=I_{r+1}(Y)+I_{s+1}(Z)+I_1(YZ)$. Assume first $M,N\ge t$. On the dense stratum, $Y$ has rank $r$ and $Z$ has rank $s$ with image in $\ker Y$. Its dimension is $r(M+t-r)+s(N+t-r-s)$, so $h=(M-r)(t-r)+(N-s)(t-s)+rs$.
Give $y_{ij},z_{jk}$ weights $ij,jk$ and refine the weight order by a monomial order. For $1\le a<M$, take the minor of $Y$ in rows $a+1,\ldots,a+l$ and columns $1,\ldots,l$, with $l=\min(t,M-a)$. For $1\le b<N$, take the minor of $Z$ in rows $1,\ldots,l'$ and columns $b+1,\ldots,b+l'$, with $l'=\min(t,N-b)$. Multiply these minors by the northwest $k$-minors of $YZ$ for $1\le k\le t$; call the product $f$. Strict rearrangement makes each diagonal term of a $Y$- or $Z$-minor its leading term. In the $k$-minor of $YZ$, the diagonal term for the Cauchy--Binet summand with indices $j_1<\cdots<j_k$ has weight $2\sum_{i=1}^k i j_i$. This weight is uniquely maximal for $j_i=t-k+i$. The separate minors of $Y$ and $Z$ use the variables $y_{ij}$ with $i>j$ and $z_{jk}$ with $k>j$, each once. The product minors supply $y_{i,t-k+i}$ and $z_{t-k+i,i}$ for $1\le i\le k\le t$, exactly the remaining variables. The leading monomial of $f$ is therefore squarefree with coefficient one.

At $P$, pivoting on a rank-$r$ minor shows that an $l$-minor of $Y$ has order at least $(l-r)_+$, where $a_+=\max(a,0)$. The analogous bound for $Z$ is $(l'-s)_+$. The $k$-minor of $YZ$ has order at least $k$ from its entries and at least $(k-r)_++(k-s)_+$ from Cauchy--Binet. The larger bound is $k+(k-r-s)_+$. Adding all bounds gives, with $\delta=t-r-s$,
\[
 (M-t)(t-r)+\binom{t-r}{2}+(N-t)(t-s)+\binom{t-s}{2}
 +\binom{t+1}{2}+\binom{\delta+1}{2}=h .
\]
Hence $f\in P^{(h)}$. Theorem~\ref{intro:squarefree} now applies in positive characteristic.

The integral models have geometrically prime fibers of constant height \cite{PTW25}. For the nullcone and for $M,N\ge t$, Lemma~\ref{lem:ag-specialize} gives the same initial filtrations in characteristic zero. Lifting the Hilbert basis as in Theorem~\ref{intro:squarefree} gives finite generation.

For smaller matrices work over an algebraic closure. Add rows to $Y$ and columns to $Z$ until both outer dimensions are at least $t$. Write $S',P'$ for the enlarged ring and prime. Inclusion of the old variables gives $\iota:S\to S'$. Setting the new variables to zero gives $\pi:S'\to S$ with $\pi\iota=\mathrm{id}$. The generators give $\iota(P)\subseteq P'$ and $\pi(P')\subseteq P$. By the Zariski--Nagata theorem \cite[\S2]{DDGHN} both inclusions persist at every symbolic order. Indeed, old Hasse derivatives commute with $\iota$ and $\pi$, and derivatives involving new variables vanish on $\iota(S)$. Thus $\mathcal R_s(P)$ is a retract of $\mathcal R_s(P')$, and $G_s(P)$ is a quotient of $\mathcal R_s(P)$.

The complete-intersection open in Lemma~\ref{lem:ag-specialize} shows that symbolic powers commute with extension of the ground field. Faithful flatness descends generation in bounded filtration degree. For $P\ne0$, each $P^{(n)}$ contains $P^n\ne0$ and hence has zero annihilator in the polynomial ring. The graded family therefore satisfies the hypotheses of \cite[Theorem~3.4]{HNN}, which gives the common finite limit.
\end{proof}

For each nonzero $P$ in Corollary~\ref{intro:nullcones}, finite generation gives $P^{(mn)}=(P^{(m)})^n$ for some $m$ and all $n\ge1$ \cite[Proposition~3.1]{GS21}. Taking $\operatorname{Proj}$ of this Veronese identifies the symbolic blowup with the blowup along $P^{(m)}$.

\section{Symbolic powers, initial ideals and tangent cones}\label{applications}
Corollary~\ref{intro:tangent} gives the same two subsequences for symbolic powers and tangent cones. We now compare these functions with the regularity of initial ideals of ordinary powers.

Let $M$ be an ideal of a Noetherian local ring $(A,\m)$, and let $I\subset C$ and $L\subset S$ be homogeneous ideals in standard graded polynomial rings. For a fixed term order $\prec$ on $S$, the three functions of Herzog, Hoa and Trung are
\begin{equation}\label{eq:three}
 a_1(n)=\reg\operatorname{gr}_{\m}(A/M^n),\quad
 a_2(n)=\reg_C I^{(n)},\quad
 a_3(n)=\reg_S(\inw_\prec(L^n)).
\end{equation}
We say that the \emph{strong form} of Question $i$ holds if there are fixed rings and ideals for which
\begin{equation}\label{strong-condition}
 \liminf_{n\to\infty}\frac{a_i(n)}n<\infty,\qquad
 \limsup_{n\to\infty}\frac{a_i(n)}n=\infty .
\end{equation}
Consider the homogeneous branch construction in $C[u,t]$ with $F=t(t-u)$ and $N=tQ+(t-u)J$. Compare $t$-exponents first, then $u$-exponents, and use a term order $\sigma$ on $C$ to break ties. With $E_n,H_n$ as in Proposition~\ref{prop:branch-tangent},
\[
 \inw\big((F)+N^n\big)=
 (t^2,\ t u^{n-1}\inw_\sigma H_n,\ u^n\inw_\sigma E_n).
\]
Indeed, modulo $F$ the normal forms are $u^{n-1}(t(a+b)-ub)$ with $a\in Q^nC[u]$ and $b\in J^nC[u]$. Their $t$-coefficients give $u^{n-1}H_nC[u]$, and setting $a=-b$ gives $u^nE_nC[u]$. For the pencil, $(F)+N^2$ contains the quadric $F$, while $((F)+N)^2$ starts in degree four. To realize saturation by ordinary powers we use the graph of $gt=1$.

\begin{theorem}\label{thm:transfer}
For every nonzero proper homogeneous ideal $I\subset k[x_1,\ldots,x_d]$ there are a homogeneous ideal $L$, a block order $\prec$ and an ideal $M$ of a regular local ring as in \eqref{eq:three} such that, for every $n\ge1$,
\[
 a_2(n)\le a_3(n),\qquad 2a_2(n)-1\le a_1(n)\le2a_3(n)+d .
\]
With generic reverse lexicographic coordinates in the coefficient block one also has $a_3(n)\le\tfrac32(a_1(n)+1)$. Such coordinates exist over an uncountable ground field, or after a purely transcendental extension. If $I$ is geometrically prime, the two target ideals may be chosen geometrically prime.

Suppose $\limsup a_2(n)/n=\infty$ and use this generic block order. The constructed triple satisfies \eqref{strong-condition} on common subsequences if and only if $a_3(n)=O(n)$ on some infinite set of orders. Equivalently one may require $a_1(n)=O(n)$ on some infinite set.
\end{theorem}

For Theorem~\ref{thm:transfer}, take $C=k[x_1,\ldots,x_d]$ and choose a homogeneous $g$ of degree $s$ such that $J_n:=I^{(n)}=I^n:g^\infty$ for all $n$ (Proposition~\ref{prop:ambient-growth}). Put $V=C[u]$, $S=V[t]$, $L=(I,gt-u^{s+1})$ and $A_{n,0}=L^n\cap V$. At $u=1$, evaluation at $t=1/g$ puts the contraction of $(I,gt-1)^n$ inside $J_n$. Conversely $gt-1$ is nilpotent modulo that power, so $g$ is a unit there and the contraction contains $J_n$. Rescaling by $u$ gives $A_{n,0}[u^{-1}]=J_nV[u^{-1}]$.

Give $x_i,u,t$ bidegrees $(1,0),(0,1),(-s,s+1)$. The shifts $(h,b)$ in a minimal bigraded resolution of $A_{n,0}$ have $h,b\ge0$. After inverting $u$, the strand of $u$-degree zero resolves $J_n$ over $C$. Each minimal shift $h$ of $J_n$ thus comes from a shift of $A_{n,0}$ of total degree at least $h$ at the same index.

Give $V_1$ weight two and $t$ weight one. The lowest-weight part of a homogeneous form consists of its terms of highest $t$-degree. Let $A_{n,j}\subset V$ consist of the coefficients of $t^j$ in elements of $L^n$ of $t$-degree at most $j$. Fix a term order $\sigma$ on $V=C[u]$ and let $\prec$ compare $t$-exponents first and use $\sigma$ to break ties. The weight and monomial initial ideals are respectively
\[
 W_n=\bigoplus_{j\ge0}t^j A_{n,j},\qquad \inw_\prec(L^n)=\bigoplus_{j\ge0}t^j\inw_\sigma A_{n,j}.
\]
For fixed $n$ the ideals $A_{n,j}$ increase with $j$ and stabilize. Set $A_{n,-1}=0$ and put $U_{n,j}=A_{n,j}/A_{n,j-1}$ and $B_{n,j}=\inw_\sigma(A_{n,j})/\inw_\sigma(A_{n,j-1})$. We suppress $n$ when it is fixed. Put $b_i(N)=\End\operatorname{Tor}_i^V(k,N)$.

For a basis $v_1,\ldots,v_{d+1}$ of $V_1$, substitute $v_i=X_i^2$ in $D=k[X_1,\ldots,X_{d+1},t]$. Set $A=D_{D_+}$ and $M=LA$. The extension is free on squarefree $X$-monomials with disjoint supports. Lowest-degree forms therefore give $\operatorname{gr}_{\m}(A/M^n)=D/W_nD$; local units only rescale them. The flat substitution preserves minimal resolutions and doubles their $V$-degrees.

\begin{proposition}\label{layers-common}
For this construction,
\begin{equation}\label{eq:layers}
 a_1(n)+1=\max_{i,j}\{2b_i(U_{n,j})+j-i\},\qquad
 a_3(n)=\max_{i,j}\{b_i(B_{n,j})+j-i\}.
\end{equation}
\end{proposition}
\begin{proof}
Multiplication by $t$ is injective on both ideals. Reduction modulo $t$ of either minimal bigraded resolution is therefore exact and minimal. Its $t$-degree $j$ strand resolves $U_j$ or $B_j$ over $V$. The total degrees of the resulting shifts give the two formulas, including the shift by one for passage to $D/W_nD$.
\end{proof}

\begin{proof}[Proof of Theorem~\ref{thm:transfer}]
A common weight for Gr\"obner bases of $A_{j-1}\subset A_j$ gives a flat degeneration of $U_j$ to $B_j$. Upper semicontinuity of Koszul homology gives $b_i(U_j)\le b_i(B_j)$. A minimal shift $h$ of $J_n$ at index $i$ lifts to a shift $b\ge h$ of $U_0=A_{n,0}$. Hence \eqref{eq:layers} gives $a_3(n)\ge h-i$ and $a_1(n)\ge2(h-i)-1$. Maximizing proves the lower bounds. The upper bound $a_1\le2a_3+d$ follows since $i\le d+1$ and $j\ge0$.

Choose generic reverse lexicographic coordinates simultaneously for all $A_{n,j}$. The countably many required open sets contain a common point over an uncountable field, or over a purely transcendental extension. Bayer--Stillman gives $\reg\inw_\sigma A_j=\reg A_j$ \cite{BS87}. With $T=a_1(n)+1$, \eqref{eq:layers} implies $\reg U_j\le T/2$ and $j\le T$ when $U_j\ne0$. Successive extensions give $\reg A_j\le T/2$, so the quotient sequence of initial ideals gives $\reg B_j\le T/2$. Since $B_j$ and $U_j$ have the same Hilbert function, \eqref{eq:layers} gives $a_3\le3T/2$. The common-subsequence criterion follows.

For $I=P$ prime, monicity in $u$ makes $S/L$ free over $(C/P)[t]$. It embeds in its localization $(C/P)_g[u]$, so $L$ is prime. For the local construction take $v_i=x_i+u$, $v_{d+1}=u$ and substitute $v_i=X_iY_i$. Their product is nonzero in $(C/P)_g[u]$. The substitution is free on monomials with $\min(\deg_{X_i},\deg_{Y_i})=0$ in each pair. After inverting $\prod v_i$ the quotient is a Laurent polynomial extension of a domain. Flatness makes this product regular before localization, proving primality. The same basis gives \eqref{eq:layers} by disjoint supports. The local dimension is $2d+3$. The construction commutes with field extension and the coefficient order can be chosen independently of this basis.

\end{proof}

\begin{corollary}\label{cor:finite-version}
There is a geometrically prime homogeneous ideal $L$ in a polynomial ring in seven variables and a fixed term order $\prec$ with $\reg\inw_\prec(L^n)\ge 4n^2/3-O(n)$. A prime in a regular local ring of dimension thirteen has tangent-cone regularity at least $8n^2/3-O(n)$.
\end{corollary}
\begin{proof}
Apply Theorem~\ref{thm:transfer} over an algebraically closed field to the five-variable cubic-pencil prime of Hà and Trung \cite[Theorem~1.4]{HT}. The graph adds two variables, and the prime-preserving local substitution gives dimension $2\cdot5+3$.
\end{proof}
Applying the same construction to the prime of Theorem~\ref{intro:exponents}(1) in $3r$ variables gives initial ideals in $3r+2$ variables and tangent cones in local dimension $6r+3$. Their regularities are bounded below by $(1-o(1))n^{2r-2}$ and $(2-o(1))n^{2r-2}$, respectively. 

At the homogeneous vertex $\reg\operatorname{gr}_{\m}(C_{C_+}/I^nC_{C_+})+1=\reg I^n$. Over an infinite field, Brodmann's theorem \cite{Brod} gives finitely many associated primes for all powers at each step of a filter-regular sequence. One can thus choose reverse lexicographic coordinates with $\reg\inw(I^n)=\reg I^n$ for all $n$ \cite{BS87}, also after transcendental extension of a finite field.

\subsection{A prime in a polynomial ring}

\begin{question}\label{q:polynomial-prime}
Does there exist a geometrically prime homogeneous ideal in a standard polynomial ring whose symbolic regularity has finite lower slope and infinite upper slope?
\end{question}
To test whether the prime on the quartic can be lifted, work under the hypotheses of Theorem~\ref{thm:osc}. Write $B=k[a,b]$ and present $R$ as $S/(X_0V^3-Y_0U^3)$, where $S=B[X_0,Y_0,U,V]$ and the four variables map to $x^3,y^3,tx,ty$, respectively. The inverse image $P_0$ of $\mathfrak p$ is geometrically prime of height two. Its contraction to $B[X_0,Y_0]$ is generated by
\[
 H=b^3(X_0^2+Y_0^2)-(a^3-3ab^2)X_0Y_0.
\]
Indeed $H$ is the product of the three conjugates of $f$ up to a unit. It is primitive and irreducible: over $k(a,b)$ the quadratic roots are conjugate and their cubes are distinct.
\begin{proposition}\label{ghkt:liftobstruction}
For $0\le l\le n$, the part of $P_0^{(n)}$ of $(U,V)$-degree $l$ satisfies
\[
 (P_0^{(n)})_{l}=H^{n-l}(P_0^{(l)})_l,
\]
with $P_0^{(0)}=S$. In particular, none of the nonzero elements of $(\mathfrak p^{(n)})_{(m,l)=(n,1)}$ for $n>1$ lifts to the corresponding part of $P_0^{(n)}$.
\end{proposition}
\begin{proof}
Work over the discrete valuation ring $D=B[X_0,Y_0]_{(H)}$. Put $c=a/b$, $v=X_0/Y_0$ and $r=U/V$. Modulo the prime, $r^2-cr+1=0$ and $v=r^3=(c^2-1)r-c$, so $r=r_0=(v+c)/(c^2-1)$ in the residue field. The denominators are units in $D$. On $V\ne0$ the localized prime is $(H,r-r_0)$ in $D[r,V^{\pm1}]$, with these two regular parameters at its generic point. For $G$ of $(U,V)$-degree $l$, expand $V^{-l}G=\sum_{i=0}^l c_i(r-r_0)^i$. Symbolic order at least $n$ gives $H^{n-i}\mid c_i$ in $D$. Thus every original coefficient is divisible by $H^{n-l}$ in $D$, hence in $B[X_0,Y_0]$ by primality of $H$. Division by $H^{n-l}$ lowers the order by $n-l$, proving the formula. For $l=1$, a form of cube-variable degree zero has image $t(Ax+By)$ with $A,B\in k[a,b]$. Divisibility by the binary quadratic $f$ forces $A=B=0$. Thus multiplication by $H^{n-1}$ requires cube-variable degree at least $2n-1>n$ for $n>1$.
\end{proof}

Grade $S$ by the three blocks $(a,b)$, $(X_0,Y_0)$ and $(U,V)$. Put $F=aUV-b(U^2+V^2)$, $G=X_0V^3-Y_0U^3$ and $J=(F,G)$. For $n\ge2$, a nonzero $(i,j,l)$-piece of $P_0^{(n)}/P_0P_0^{(n-1)}$ requires

\begin{equation}\label{eq:prime-window}
                       i\ge n,\qquad j\ge n,\qquad n\le l\le3n .
\end{equation}
Indeed on $V\ne0$ put $r=U/V$. The two equations eliminate $X_0$ and impose $ar-b(r^2+1)=0$. The coefficients $r,r^2+1$ generate the unit ideal, so these equations define an integral complete intersection with ideal $(P_0)_V$. The chart $U\ne0$ is symmetric. Powers on both charts are primary, so $P_0^{(n)}=J^n:(U,V)^\infty$.
Over $k(U,V)$, independent linear coordinate changes in the first two blocks make $F,G$ coordinate variables. A form of first degree $i<n$ belonging to $(F,G)^n$ is divisible by $G^{n-i}$ there. Primitivity of $G$ over $k[U,V]$ gives the same divisibility in $S$. The quotient belongs to $P_0^{(i)}$, since $G$ has order one at $P_0$. Interchanging the first two blocks gives divisibility by $F^{n-j}$ when $j<n$. If $l<n$, Proposition~\ref{ghkt:liftobstruction} gives the factor $H^{n-l}$. In each case the form belongs to $P_0P_0^{(n-1)}$.

Finally $F,G$ form a regular sequence in $S$. The relations between consecutive generators $F^hG^{n-h}$ of $J^n$ freely generate its first syzygy module. Their third degrees are at most $3n+2$. Taking local cohomology of this two-term resolution embeds $H^1_{(U,V)}(J^n)$ into a sum of shifts of $H^2_{(U,V)}(S)$, whose largest unshifted third degree is $-2$. Since $P_0^{(n)}/J^n=H^0_{(U,V)}(S/J^n)\simeq H^1_{(U,V)}(J^n)$, the two ideals agree for $l>3n$. This proves \eqref{eq:prime-window}. The first two degrees in this range remain uncontrolled, leaving Question~\ref{q:polynomial-prime} open.

For a projective surface, local cohomology of $P^{(n)}/P^n$ detects the degrees in which symbolic regularity exceeds ordinary regularity. For the multiplicity of this quotient when the symbolic Rees algebra is finitely generated, see~\cite{HPV08}.
\begin{proposition}\label{prop:defect}
Let $S$ be a standard polynomial ring with irrelevant ideal $\m$, and let $P\ne0$ be a homogeneous prime with $\dim S/P=3$. Set $T_n=P^{(n)}/P^n$ and $r_n=\reg P^n$. If $\reg P^{(n)}>r_n$, then
\[
 \reg P^{(n)}=2+\operatorname{end}H^1_{\m}(S/P^{(n)}).
\]
In degrees $t\ge r_n-1$ one has $H^1_{\m}(S/P^{(n)})_t\simeq H^2_{\m}(T_n)_t$. In particular, if the projective non-complete-intersection locus is finite or empty, then $\reg P^{(n)}\le r_n$ for every $n$.
\end{proposition}
\begin{proof}
Localization at $P$ gives $\dim T_n\le2$. The sequence $0\to T_n\to S/P^n\to S/P^{(n)}\to0$ gives surjectivity on $H^i_\m$ for $i\ge2$, and primariness gives $H^0_\m(S/P^{(n)})=0$. Only $H^1_\m$ can therefore give excess regularity. In degrees $t\ge r_n-1$, both $H^1_\m(S/P^n)$ and $H^2_\m(S/P^n)$ vanish, giving the isomorphism. Under the last hypothesis $\dim T_n\le1$ because powers of a complete-intersection prime are locally primary. Surjectivity then includes $i=1$.
\end{proof}

\subsection{Coefficient ideals and persistence of large generators}
\begin{proposition}\label{prop:graphfinite}
Use the fixed generic coefficient coordinates of Theorem~\ref{thm:transfer}. Set
$R_n=\max_{\substack{0\le j\le n\\ A_{n,j}\ne0}}\reg_V A_{n,j}$.
Then $R_n\le a_3(n)\le R_n+n$. If $\limsup_{n\to\infty} a_2(n)/n=\infty$, the three functions oscillate as in \eqref{strong-condition} on common subsequences if and only if $R_n=O(n)$ on an infinite set.
\end{proposition}
\begin{proof}
The given generators of $L^n$ have $t$-degree at most $n$. For the $t$-first block order, neither taking an $S$-polynomial nor reducing it exceeds the larger input $t$-degree. Buchberger's algorithm gives $B_{n,j}=0$ for $j>n$.

Write $C_j=\inw_\sigma A_{n,j}$ and $C_{-1}=0$. Genericity gives $\reg C_j=\reg A_{n,j}$. The exact sequences for $B_j=C_j/C_{j-1}$ give $\reg C_j\le\max_{i\le j}\reg B_i$ and $\reg B_j\le\max\{\reg C_j,\reg C_{j-1}-1\}$, with $\reg0=-\infty$. Apply \eqref{eq:layers} in the form $a_3(n)=\max_j(j+\reg B_j)$, then use Theorem~\ref{thm:transfer}.

\end{proof}
For the pencil $I\subset C=k[a,b,x,y,z]$ of Theorem~\ref{thm:osc}, set $g=x^3+z^3$ and $L=(I,gt-u^4)$. The primary components are comaximal on $D(g)$, so $I^{(s)}=I^s:g^\infty$ for all $s$.

\begin{theorem}\label{thm:graph-obstruction}
Under the hypotheses of Theorem~\ref{thm:osc}, there is $c_p>0$ such that, for all sufficiently large $n$,
\[
 \max_{0\le j\le n}\omega(A_{n,j})\ge c_p n\log n .
\]
\end{theorem}
\begin{proof}
At $u=1$ the coefficient ideals become
\begin{equation}\label{eq:affine-coeff}
 A_{n,j}|_{u=1}=\sum_{i=0}^j g^i I^{(n-i)}\qquad(0\le j\le n).
\end{equation}
Evaluation at $u=1$ preserves the $t^j$-coefficient. Conversely, express $P(t)\in(I,gt-1)^n$ in the product generators and homogenize to a common total degree using $u$. This gives a lift in $L^n$ of the same $t$-degree. Both $g$ and $t$ are units modulo $(I,gt-1)^n$. For $\deg_t P\le j$, put $w=1/t$ and $H(w)=w^jP(1/w)$. Then $P\in(I,gt-1)^n$ if and only if $H\in(I,w-g)^nC_g[w]$, since $w$ is a unit modulo the latter ideal. Writing $H=\sum_{i=0}^j d_i(w-g)^i$, this means $d_i\in I^{n-i}C_g\cap C=I^{(n-i)}$. The possible constant terms $H(0)$ give \eqref{eq:affine-coeff}.

In $R_0=k[a,b,x,y]$ put $D_m=((x^3,y^3)^m:f^m)$, with image $\overline D_m$ modulo $f$. At $z=0$, $I^{(s)}$ has image $f^sD_s$. Thus \eqref{eq:affine-coeff} has image $\sum_{i=0}^j x^{3i}f^{n-i}D_{n-i}$. Put $m=n-j\ge1$. Divide by $f^m$ and reduce modulo $f$. Only the term $i=j$ survives if $\overline D_m\ne0$, giving $x^{3j}\overline D_m$.

If $A_{n,j}$ is generated in degrees at most $b$, the homogeneous components of the evaluated generators generate its homogeneous image at $u=1,z=0$ in degrees at most $b$. Division by $f^m$ lowers degrees by $3m$, and multiplication by $x^{3j}$ in the domain $R_0/(f)$ shifts degrees by $3j$. Hence $\omega(A_{n,j})\ge3n+\omega(\overline D_m)$ whenever $\overline D_m\ne0$.

Take $s=m_\ell$ and $m=\rho s=n_\ell$ as in Corollary~\ref{sup-growth}. By Lemmas~\ref{sup-gen} and~\ref{cor:rays}, $D_m$ vanishes below binary degree $m+1$, where its two basis elements have parameter degree $\rho d(s)$. One is $yG_s^\rho$. For an indeterminate $\tau$, set $x=\tau$, $y=b=1$, $a=\tau+\tau^{-1}$. Then $f=0$ and $yG_s^\rho\ne0$ by Corollary~\ref{sup-growth} and Proposition~\ref{sup-recursion}. This nonzero class is a minimal generator of $\overline D_m$. Indeed, there are no elements of smaller binary degree, and at this first binary degree there are none of smaller parameter degree. Hence
\[
 \omega(\overline D_{n_\ell})\ge n_\ell+1+\rho d(m_\ell)
 \ge c'_p n_\ell\log n_\ell \qquad(\ell\gg0).
\]
For each large $n$, take $n_\ell\le n<n_{\ell+1}$ and $j=n-n_\ell$, so $m=n_\ell$. Since $n_{\ell+1}\le(\rho+1)n_\ell$, we have $n_\ell\ge n/(\rho+1)$ and $\log n_\ell\ge\tfrac12\log n$ for $n\ge(\rho+1)^2$. The two degree bounds give $\omega(A_{n,j})\ge c_p n\log n$ with $c_p=c'_p/(2(\rho+1))$.

\end{proof}

\begin{proof}[Proof of Theorem~\ref{intro:graph}]
Put $b=\omega(\inw_\prec L^n)$. Removing the $t$-powers from the monomial generators of $t$-degree at most $j$ gives generators of $\inw_\sigma A_{n,j}$ in degrees at most $b$. Lifting a minimal set to a homogeneous Gr\"obner basis gives $\omega(A_{n,j})\le b$. The result follows from Theorem~\ref{thm:graph-obstruction}.

\end{proof}

For any homogeneous separator $g\notin(f,z)$, its image in $C/(f,z)$ is a nonzerodivisor. Multiplication by its $j$th power gives the degree shift $j\deg g$, so the same proof gives the shift $3m+j\deg g$ and the same asymptotic lower bound.

\end{document}